\documentclass{amsart}
\usepackage[T1]{fontenc}
\usepackage{lmodern,amsmath,amssymb,mathtools,amsthm,microtype,mathabx}
\usepackage[shortlabels]{enumitem}
\usepackage{xcolor}
\usepackage[pdfusetitle,colorlinks,linkcolor=blue,citecolor=blue,urlcolor=red]{hyperref}

\newif\ifshowaudit
\showaudittrue 
\ifshowaudit
  \hypersetup{linkcolor=.,citecolor=.}
  
\else
  
\fi

\mathtoolsset{centercolon}
\let\le\leqslant

\let\ge\geqslant

\newtheorem{theorem}{Theorem}[section]
\newtheorem{corollary}[theorem]{Corollary}
\newtheorem{lemma}[theorem]{Lemma}
\newtheorem{proposition}[theorem]{Proposition}
\theoremstyle{remark}
\newtheorem{remark}[theorem]{Remark}
\numberwithin{equation}{section}
\newcommand{\E}{\mathbb E}
\newcommand{\Prob}{\mathbb P}
\newcommand{\dd}{\mathrm{d}}
\newcommand{\one}{\mathbf 1}
\newcommand{\Pj}{\mathcal P}
\newcommand{\D}{\mathcal D}

\DeclareMathOperator{\depth}{depth}
\newcommand{\compactmath}{\thinmuskip=2mu\relax\medmuskip=2mu\relax\thickmuskip=3mu\relax}

\title[UMD, UMD$^+$, and Stein]{UMD spaces, UMD$^+$ spaces, and Bourgain's vector-valued Stein inequality}

\author{Jan van Neerven}

\date{\today}
\hypersetup{pdfauthor={Jan van Neerven}, pdftitle={UMD spaces, UMD+ spaces, and Bourgain's vector-valued Stein inequality}, pdfsubject={Randomised martingale inequalities on a Banach space and its dual}, pdfkeywords={UMD, one-sided UMD, Stein property,  martingales, Walsh and Ornstein--Uhlenbeck semigroups}}
\begin{document}

\begin{abstract}
In this paper we prove that the implications from UMD to \(\mathrm{UMD}^+\) and from \(\mathrm{UMD}^+\) to Bourgain's vector-valued Stein property are strict. In fact, we construct a Banach space $X$ with the vector-valued Stein property which is UMD$^-$ but not UMD$^+$, and whose dual $X^*$ has the vector-valued Stein property and is UMD$^+$ but not UMD$^-$. In this example, both $X$ and $X^*$ have Pisier's contraction property. For each \(1<p<\infty\), we characterise \(\mathrm{UMD}^+\) for an arbitrary complex Banach space \(E\) by a dimension-free estimate for randomised time increments of the Walsh semigroup on \(L^p(E)\). For the Ornstein--Uhlenbeck semigroup the estimate on the Gaussian line already suffices. In both cases the optimal constant equals the upper randomised martingale constant \(\beta^+_{p,E}\), even if the partition points are restricted to a prescribed sequence of positive times tending to zero. As a consequence of our results, the Laplacian on \(L^p(\mathbb R;X)\) can be \(R\)-sectorial even when \(X\) fails UMD.
\end{abstract}

\maketitle

\section{Introduction}

Many estimates for vector-valued extensions of operators acting on an $L^p$-space reflect a geometric property of the range space. For instance, by Kwapie\'n's theorem \cite{Kwapien}, the Fourier transform extends to a bounded operator on \(L^2(\mathbb R;X)\) if and only if \(X\) is isomorphic to a Hilbert space. For \(1<p<\infty\), Burkholder \cite{Burkholder} proved that the Hilbert transform is bounded on \(L^p(\mathbb R;X)\) whenever \(X\) is a UMD space, and Bourgain \cite{BourgainHilbert} proved the converse.

For UMD Banach spaces $X$, Bourgain's vector-valued Stein inequality gives uniform control of random sums of conditional expectations in $L^p(\Omega,X)$, where $\Omega$ is a probability space. Between the UMD inequality and this version of Stein's inequality lies Garling's upper randomised martingale inequality, which defines the UMD$^+$ property. The first question addressed in this paper is whether either of the two implications $$ \hbox{UMD} \ \implies \ \hbox{UMD}^+ \ \implies \ \hbox{Stein} $$ is strict. The second question is how to recognise the UMD$^+$ property of a complex Banach space \(E\) from the Walsh or Ornstein--Uhlenbeck semigroup on \(L^p(E)\), where \(1<p<\infty\).

The first main result of this paper shows that both implications are strict: Theorem~\ref{main} constructs a space \(X\) with the Stein property for which the upper randomised martingale inequality fails, and whose dual \(X^*\) has the Stein property and satisfies the upper inequality, but fails UMD. The spaces $X$ and $X^*$ also have Pisier's contraction property. The existence of such spaces gives a negative answer to Problem~P.7 in \cite{HNVW2}, even within the class of Banach spaces with Pisier's contraction property. Indeed, for \(1<p<\infty\), the Laplacian on \(L^p(\mathbb R;E)\) is \(R\)-sectorial precisely when \(E\) has the Stein property \cite[Theorem~4.1 and Corollary~4.5]{Nv}. This applies to both \(X\) and \(X^*\), although neither space is UMD (see Corollary~\ref{spectral:cor}).

For the Walsh and Ornstein--Uhlenbeck families, the UMD property is equivalent to a dimension-free bound for the $H^\infty$-calculus of their negative generators on a sector of angle less than $\pi/2$ \cite{BCCR,NvOU}, and the Stein property is equivalent to their dimension-free $R$-sectoriality of angle less than $\pi/2$ \cite{Nv}. For each \(1<p<\infty\), we prove that a complex Banach space \(E\) has \(\mathrm{UMD}^+\) if and only if the Walsh semigroup satisfies a dimension-free estimate for randomised sums of successive increments along each orbit \(t\mapsto T_t f\) on \(L^p(E)\). The same characterisation holds for the Ornstein--Uhlenbeck semigroup. For each family the least admissible constant equals the upper randomised martingale constant \(\beta^+_{p,E}\) (Theorem~\ref{thm:increments}). In the Gaussian case we obtain the full constant already in dimension one. In either case it suffices to consider partitions with points in any prescribed set of positive times accumulating at zero. The same assertions hold for the resolvents \((I+tA)^{-1}\) of the negative generators \(A\).

The results just described fit into the longer chain
\[ \mathrm{UMD}\ \Longrightarrow\ \mathrm{UMD}^+\ \Longrightarrow\ \textup{Stein}\ \Longrightarrow\ \textup{superreflexivity} \ \Longrightarrow\ K\text{-convexity}. \]
By Enflo's renorming theorem \cite{Enflo}, a Banach space \(E\) is \emph{superreflexive} if and only if it admits an equivalent uniformly convex norm. By Pisier's renorming theorem \cite{PisierCotype} this is equivalent to \(E\) having \emph{martingale cotype \(q\)} for some \(2\le q<\infty\). For a given \(q\), the latter condition means that every finite \(E\)-valued \(L^q\)-martingale \((M_k)_{k=0}^L\) starting at zero satisfies
\[ \Big(\sum_{k=1}^L\|M_k-M_{k-1}\|_{L^q(E)}^q\Big)^{1/q} \le C\|M_L\|_{L^q(E)} \]
with a constant independent of the martingale and its length. The same \(q\) is an exponent of uniform convexity for a suitable equivalent norm on \(E\). In this norm, two unit vectors at distance \(\varepsilon\) have a midpoint of norm at most \(1-c\varepsilon^q\), for some \(c>0\) independent of the two vectors \cite{PisierMart}.

Mart\'inez, Torrea and Xu \cite{MTX} characterised martingale cotype by a Littlewood--Paley inequality for the Poisson semigroup subordinated to the Ornstein--Uhlenbeck semigroup. Xu obtained the following dimension-free characterisation for the Ornstein--Uhlenbeck and Walsh semigroups themselves. Fix \(1<p<\infty\) and let \((T_t)_{t\ge0}\) denote either the Walsh or the Ornstein--Uhlenbeck semigroup in dimension \(d\). Then \(E\) has martingale cotype \(q\) if and only if the Littlewood--Paley estimate
\[ \Bigl\|\Bigl(\int_0^\infty \|t\,\partial_t T_t f\|_E^q\,\frac{\dd t}{t}\Bigr)^{1/q}\Bigr\|_{L^p} \le C_{p,q,E}\|f\|_{L^p(E)} \]
holds with a constant independent of \(d\). The outer norm is taken on the uniform sign cube for Walsh and on standard Gaussian space for Ornstein--Uhlenbeck. Thus either family characterises superreflexivity by the existence of a finite exponent \(q\) in this estimate \cite[Examples~A.9--A.10 and Remark~A.11]{Xu}.

Finally, \(E\) is \emph{\(K\)-convex} if the \emph{Rademacher projections}
\[ f\mapsto\sum_{j=1}^d r_j\,\E(r_j f) \quad\text{on }L^2(\{-1,1\}^d;E) \]
are bounded uniformly in \(d\). Here \(r_j\) is the \(j\)-th coordinate function. By Pisier's analyticity theorem \cite{Pisier}, this is equivalent, for either family, to dimension-free sectoriality of the negative generators at an angle less than \(\pi/2\).

\begin{table}[tbp]
\centering
\renewcommand{\arraystretch}{1.15}
\setlength{\fboxsep}{5pt}
\fbox{\begin{tabular}{@{}l@{\quad}l@{\quad}l@{}}
\emph{Property of \(E\)} & \emph{Dimension-free property} & \emph{Reference}\\[2pt]
UMD & bounded \(H^\infty\)-calculus of angle \(<\pi/2\) & \cite{NvOU}, \S\ref{sec:spectral}\\
\(\mathrm{UMD}^+\) & upper bound for randomised time increments & Thm.~\ref{thm:increments}\\
Stein & \(R\)-sectoriality of angle \(<\pi/2\) & \cite{Nv}\\
superreflexivity & Littlewood--Paley estimate for some \(2\le q<\infty\) & \cite{PisierMart,Xu}\\
\(K\)-convexity & sectoriality of angle \(<\pi/2\) & \cite{Pisier}
\end{tabular}}\par\medskip
\caption{Geometric properties of \(E\) characterised by the Walsh and Ornstein--Uhlenbeck semigroups on \(L^p(E)\) for fixed \(1<p<\infty\). All bounds, angles and exponents are independent of the dimension.}\label{tab:semigroups}
\end{table}

The last two implications in the chain are strict. For \(1<p,q<\infty\) with \(p\ne q\), Qiu's iterated \(L^p(L^q)\) lattice is superreflexive \cite[Corollary~5.3]{Qiu} and fails Stein by \cite[Section~3]{NvSR}, using Qiu's lower bound \cite[Theorem~3.10]{Qiu}. Bourgain had earlier constructed the first superreflexive lattices failing UMD \cite[Section~2]{BourgainHilbert}. James's nonreflexive space of type~\(2\) \cite{James} is \(K\)-convex by Pisier's theorem \cite{Pisier}.

Table~\ref{tab:semigroups} summarises these equivalences for each semigroup separately.

The paper is organised as follows. Section~\ref{sec:prelim} states the main results and fixes the conventions for the martingale inequalities. The proof of Theorem~\ref{main} occupies Sections~\ref{sec:tree}--\ref{sec:finish}. The tree in Section~\ref{sec:tree} gives a martingale with a large randomised transform. In Section~\ref{sec:end} we estimate the maximum of the scalar square functions on the leaves of the tree and deduce a bound for the randomised transform on the dual space. Section~\ref{sec:finish} uses this estimate to prove the one-sided martingale inequalities and Pisier's contraction property. Section~\ref{sec:spectral} gives the consequences for the four operator families and proves Theorem~\ref{thm:increments}. The proof of Theorem~\ref{thm:increments} is independent of the tree construction. Its main step, Lemma~\ref{lem:recover}, recovers the successive conditional expectations of a martingale from a single orbit. The two appendices give upper and lower estimates for the Stein projection at an individual scale of the tree spaces.

\section{Preliminaries and main results}\label{sec:prelim}

\subsection{Martingale inequalities}\label{sec:martingale-inequalities}
Fix \(1<p<\infty\) and let \(E\) be a complex Banach space. A \emph{finite filtration} on a probability space \((\Omega,\mathcal F,\mathbb P)\) is an increasing sequence \((\mathcal F_k)_{k=0}^L\) of sub-\(\sigma\)-algebras of \(\mathcal F\). We write \(E_k f=\E(f\mid\mathcal F_k)\) for conditional expectation on \(L^1(\Omega;E)\). The probability space, the filtration and its length may vary freely in what follows.

An \emph{\(E\)-valued martingale difference sequence} on \(\Omega\) with respect to \((\mathcal F_k)_{k=0}^L\) is a sequence \((d_k)_{k=1}^L\) of Bochner integrable \(E\)-valued random variables such that each \(d_k\) is strongly \(\mathcal F_k\)-measurable and \(E_{k-1}d_k=0\) almost surely. We consider differences \(d_k\in L^p(\Omega;E)\). Their partial sums \(M_k=\sum_{j=1}^k d_j\), together with \(M_0=0\), form a martingale, since \(E_{k-1}M_k=M_{k-1}\).

The space \(E\) has the \emph{unconditional martingale differences property} (UMD) if there exists a finite constant \(C\ge 0\) such that, for all such sequences and every choice of deterministic signs \(\varepsilon_1,\ldots, \varepsilon_L\in\{-1,1\}\),
\[ \Big\|\sum_{k=1}^L\varepsilon_k d_k\Big\|_{L^p(\Omega;E)} \le C\Big\|\sum_{k=1}^L d_k\Big\|_{L^p(\Omega;E)} . \]

On an independent probability space \((\Omega_r,\mathcal F_r,\mathbb P_r)\) we fix a \emph{Rademacher sequence}, that is, a sequence of independent random variables \((r_j)_{j\ge1}\) with \(\mathbb P_r(r_j=1)=\mathbb P_r(r_j=-1)=1/2\). Expectation over this space is denoted by \(\E_r\). For each fixed choice of signs \(\varepsilon_k\), the signed differences \((\varepsilon_k d_k)_{k=1}^L\) again form a martingale difference sequence. Applying the UMD inequality to this sequence with the same signs \(\varepsilon_k\) gives the opposite inequality
\[ \Big\|\sum_{k=1}^L d_k\Big\|_{L^p(\Omega;E)} \le C\Big\|\sum_{k=1}^L\varepsilon_k d_k\Big\|_{L^p(\Omega;E)} . \]

Taking \(p\)-th powers and averaging over random signs gives an upper and a lower estimate for the randomised sum. The space \(E\) has the \emph{upper randomised martingale difference property} (\(\mathrm{UMD}^+\)) if there is a finite constant \(C\ge 0\) such that every such difference sequence satisfies
\begin{equation*}\tag{\(\mathrm U^+\)}\label{intro:upper} \Big\|\sum_{k=1}^L r_kd_k\Big\|_{L^p(\Omega_r\times\Omega;E)} \le C\Big\|\sum_{k=1}^L d_k\Big\|_{L^p(\Omega;E)} . \end{equation*}
It has the \emph{lower randomised martingale difference property} (\(\mathrm{UMD}^-\)) if there is a finite constant \(C\) such that
\begin{equation*}\tag{\(\mathrm U^-\)}\label{intro:lower} \Big\|\sum_{k=1}^L d_k\Big\|_{L^p(\Omega;E)} \le C\Big\|\sum_{k=1}^L r_kd_k\Big\|_{L^p(\Omega_r\times\Omega;E)} . \end{equation*}

We denote the least constants in the deterministic, upper randomised, and lower randomised inequalities by \(\beta_{p,E}\), \(\beta^+_{p,E}\), and \(\beta^-_{p,E}\), respectively, with value \(+\infty\) if the corresponding estimate fails. The averaging argument gives \(\beta^+_{p,E},\beta^-_{p,E}\le\beta_{p,E}\). Conversely, suppose that both one-sided constants are finite. For any deterministic signs \((\varepsilon_k)_k\), applying \eqref{intro:lower} to \((\varepsilon_kd_k)_k\) gives
\begin{align*}
  \Big\|\sum_k\varepsilon_kd_k\Big\|_{L^p(\Omega;E)} &\le \beta^-_{p,E}\Big\|\sum_k r_k\varepsilon_kd_k\Big\|_{L^p(\Omega_r\times\Omega;E)}\\
  &=\beta^-_{p,E}\Big\|\sum_k r_kd_k\Big\|_{L^p(\Omega_r\times\Omega;E)} \le \beta^-_{p,E}\beta^+_{p,E}\Big\|\sum_k d_k\Big\|_{L^p(\Omega;E)} .
\end{align*}
Here \((r_k\varepsilon_k)_k\) has the same law as \((r_k)_k\), and the last inequality uses \eqref{intro:upper}. Thus \(E\) is UMD if and only if it has both one-sided properties, and in this case \(\beta_{p,E}\le \beta^-_{p,E}\beta^+_{p,E}\).

For each of these three inequalities, finiteness of the constant at one exponent \(1<p<\infty\) implies finiteness at every such exponent \cite{Garling,PisierMart,VeraarRUMD}. We therefore suppress the exponent in the names of the properties and retain it in the notation for their constants.

We shall also need \eqref{intro:upper} for an \(L^p\)-martingale \((M_k)_{k=0}^m\) with an arbitrary initial value. Suppose that \(\beta^+_{p,E}<\infty\). Let \(U=\sum_{k=1}^m r_k(M_k-M_{k-1})\) and let \(r_0\) be a further independent sign. With the \(L^p\)-norm on the left taken over the martingale and the auxiliary signs, one has
\begin{equation}\label{eq:initial-value} \|U\|_p\le \|r_0M_0+U\|_p=\|M_0+U\|_p \le\beta^+_{p,E}\|M_m\|_p . \end{equation}
Indeed, on an enlarged probability space take an independent sign \(\sigma\). Starting with the trivial \(\sigma\)-algebra, reveal \(\sigma\) together with \(\mathcal F_0\), then reveal \(\mathcal F_1,\ldots,\mathcal F_m\) successively. This makes \(0,\sigma M_0,\ldots,\sigma M_m\) a martingale. Applying \eqref{intro:upper} and cancelling the common factor \(\sigma\) bounds \(\|r_0M_0+U\|_p\) by \(\beta^+_{p,E}\|M_m\|_p\). Multiplication of the randomised sum by \(r_0\) leaves its norm unchanged, and \((r_0r_k)_{k=1}^m\) has the same law as \((r_k)_{k=1}^m\). This gives the equality. For the first inequality, the average of \(r_0M_0+U\) over \(r_0\) is \(U\), and conditional expectation is contractive on \(L^p\).

The UMD property is self-dual. For the one-sided inequalities, let \(p'=p/(p-1)\) denote the conjugate exponent. Garling showed that the upper inequality at \(p\) on \(E\) implies the lower inequality at \(p'\) on \(E^*\), and that the upper inequality at \(p'\) on \(E^*\) implies the lower inequality at \(p\) on \(E\) \cite{Garling}. Every \(\mathrm{UMD}^-\) space has finite cotype, and even \(\ell^1\) has \(\mathrm{UMD}^-\) \cite{Garling,VeraarRUMD}.

A \emph{Paley--Walsh martingale difference sequence} is a martingale difference sequence for the coordinate filtration on the uniform cube \(\{-1,1\}^L\). Here \(\mathcal F_0\) is trivial and \(\mathcal F_k=\sigma(\omega_1,\ldots,\omega_k)\). Equivalently,
\[ d_k(\omega)=\omega_k a_k(\omega_1,\ldots,\omega_{k-1}) \quad\text{with }a_k:\{-1,1\}^{k-1}\to E . \]
Indeed, for each fixed prefix of length \(k-1\), the two possible values of \(d_k\) have average zero. The \emph{Paley--Walsh upper randomisation constant} at exponent \(p\) is the least constant in \eqref{intro:upper} when the inequality is restricted to these sequences, with arbitrary length \(L\ge1\). Restricting the lower inequality in the same way defines its Paley--Walsh counterpart. Both dyadic properties are likewise independent of \(p\) \cite[Section~1]{VeraarRUMD}. For the deterministic UMD inequality, the optimal constant for Paley--Walsh martingale differences equals the optimal constant over all filtrations \cite{PisierMart}. For the one-sided inequalities we shall use the fact that the full constants are recovered on sign cubes if at each step a block of \(h\) signs is revealed and the resulting difference receives a single auxiliary sign. We allow \(h\) to vary from one test to another (Lemma~\ref{lem:blocks}).

Let again \(1<p<\infty\). The space \(E\) has the \emph{Stein property} if there exists a finite constant \(C\ge 0\) such that
\begin{equation*}\tag{S}\label{intro:stein} \Big(\E_r\Big\|\sum_{j=1}^m r_j E_{k_j} f_j\Big\|_{L^p(\Omega;E)}^2\Big)^{1/2} \le C \Big(\E_r\Big\|\sum_{j=1}^m r_j f_j\Big\|_{L^p(\Omega;E)}^2\Big)^{1/2} \end{equation*}
for all finite filtrations on arbitrary probability spaces, all \(m\ge1\), all \(f_1,\ldots,f_m\in L^p(\Omega;E)\), and all choices of \(k_j\in\{0,\ldots,L\}\), with repetitions allowed. More generally, a family \(\mathcal T\) of bounded operators on a Banach space \(Y\) is \emph{\(R\)-bounded} if there exists a finite constant \(C\ge 0\) such that
\[ \Big(\E_r\Big\|\sum_{j=1}^m r_j T_j y_j\Big\|_Y^2\Big)^{1/2} \le C\Big(\E_r\Big\|\sum_{j=1}^m r_j y_j\Big\|_Y^2\Big)^{1/2} \]
for every \(m\ge1\), \(T_1,\ldots,T_m\in\mathcal T\), and \(y_1,\ldots,y_m\in Y\). The least such \(C\) is its \emph{\(R\)-bound}, denoted by \(\mathcal R(\mathcal T)\) \cite{HNVW2}. Thus \eqref{intro:stein} requires a common \(R\)-bound for the families \(\{E_0,\ldots,E_L\}\) on \(L^p(\Omega;E)\) as the filtered probability space varies. Here we use the usual second moment in the definition of an \(R\)-bound. By the Kahane--Khintchine inequalities in \(L^p(\Omega;E)\), taking the \(p\)-th moment over the signs on both sides of \eqref{intro:stein} gives an equivalent estimate on \(L^p(\Omega_r\times\Omega;E)\), with comparison constants depending only on \(p\).

The Stein property can be tested on the coordinate filtrations of uniform sign cubes. The least \(C\) in \eqref{intro:stein} for these filtrations is the dyadic \(L^p\) Stein constant of \(E\). The Stein property is independent of the exponent \(1<p<\infty\), and \(E\) has it if and only if \(E^*\) does \cite[Theorems~3.1 and~3.2 and Proposition~3.5]{Nv}. The duality argument already occurs in the proof of Eskenazis's Proposition~5 \cite[(37)--(41)]{Eskenazis}. Bourgain's argument gives \(\mathrm{UMD}^+\Rightarrow\textup{Stein}\) \cite{BourgainStein,KLW}. For UMD spaces \(E\), Hyt\"onen, Li and Naor \cite[Proposition~20]{HLN} show that one may take \(C=\beta^+_{p,E}\) in \eqref{intro:stein} if the second moment over the signs on each side is replaced by the \(p\)-th moment. In \eqref{intro:upper} the functions \(d_j\) are the successive differences of a single martingale. In \eqref{intro:stein} each \(f_j\) can be chosen freely and the sums on both sides carry the same random signs. In turn, the Stein property implies superreflexivity \cite{NvSR}.

Let \((r_i)_{i=1}^h\) and \((s_j)_{j=1}^l\) be the coordinate signs on the uniform product cube \(\Omega_{r,s}=\{-1,1\}^h\times\{-1,1\}^l\). The space \(E\) has \emph{Pisier's contraction property} \((\alpha)\) if there is a finite constant \(C\ge 0\), independent of \(h\) and \(l\), such that
\begin{equation*}\tag{\(\alpha\)}\label{intro:alpha} \Big\|\sum_{i,j}a_{ij}r_i s_j x_{ij}\Big\|_{L^p(\Omega_{r,s};E)} \le C\Big\|\sum_{i,j}r_i s_j x_{ij}\Big\|_{L^p(\Omega_{r,s};E)} \end{equation*}
for all \(h,l\ge1\), all \((x_{ij})_{1\le i\le h,\,1\le j\le l}\) in \(E\), and all complex scalars \(a_{ij}\) with \(|a_{ij}|\le1\) \cite[Section~7.5]{HNVW2}. Pisier introduced the property in \cite[Definition~2.1]{PisierAlpha}. We denote the least such constant by \(\alpha_p(E)\), with value \(+\infty\) if the estimate fails.

To see how \(\alpha_p(E)\) depends on \(p\), write \(S(r,s)=\sum_{i,j}r_i s_jx_{ij}\). For each fixed \(s\), the Kahane--Khintchine inequalities compare the \(p\)-th and second moments in \(r\). Taking the \(L^p\)-norm in \(s\) gives the first comparison in
\[ \|S\|_{L^p_{r,s}(E)} \asymp_p \|S\|_{L^p_s(L^2_r(E))} \asymp_p \|S\|_{L^2_{r,s}(E)} . \]
For the second, we regard \(S\) as a Rademacher sum in \(s\) with coefficients \(\sum_i r_i x_{ij}\) in \(L^2_r(E)\). Both comparisons are uniform in \(h,l\), the coefficients, and \(E\) \cite[Theorem~6.2.4]{HNVW2}. Applied to both sides of \eqref{intro:alpha}, they give
\begin{equation}\label{eq:alpha-exponents} \alpha_p(E)\asymp_p\alpha_2(E). \end{equation}

The \emph{triangular contraction property}, or property \((\Delta)\), introduced by Kalton and Weis \cite[(3.6)]{KaltonWeis}, requires the estimate in \eqref{intro:alpha} for the particular coefficient arrays \(a_{ij}=\one_{\{j\le i\}}\), with \(h=l=n\) and a constant independent of \(n\). The same comparison of double Rademacher sums shows that this property also is independent of \(p\). Thus \((\alpha)\) implies \((\Delta)\). The Stein property also implies \((\Delta)\) \cite[Proposition~3.7]{Nv}. Indeed, on the cube carrying the signs \(s_1,\ldots,s_n\), set \(f_i=\sum_{j=1}^n s_j x_{ij}\) and let \(E_i\) condition on \(s_1,\ldots,s_i\). Then \(E_i f_i=\sum_{j=1}^i s_j x_{ij}\), since the remaining signs have conditional mean zero. With the \(r_i\) as auxiliary signs and \(k_i=i\), the joint \(L^p\) estimate following from \eqref{intro:stein} gives
\[ \Big\|\sum_{1\le j\le i\le n}r_i s_j x_{ij}\Big\|_{L^p(\Omega_{r,s};E)} \lesssim_p C\Big\|\sum_{i,j=1}^n r_i s_j x_{ij}\Big\|_{L^p(\Omega_{r,s};E)} . \]

\subsection{Main results}

By self-duality of the Stein property, if every Stein space had \(\mathrm{UMD}^+\), then a Stein space and its dual would both have the upper inequality. Garling's duality implication would give the lower inequality on the original space, and hence UMD, as observed in \cite[Corollary~3.6]{Nv}. In the other direction, Eskenazis showed that the upper inequality on \(E^*\) already gives the dyadic Stein inequality on \(E\) \cite[Proposition~5]{Eskenazis}. Our construction gives a Stein space on which only the lower inequality holds and a dual on which only the upper inequality holds.

\begin{theorem}\label{main}
There are finite-dimensional complex Banach spaces \(X_n\), \(n\ge1\), with the following properties.
\begin{enumerate}[label=\textup{(\arabic*)},ref=\textup{(\arabic*)}]
\item \(X=(\bigoplus_{n\ge1}X_n)_{\ell^2}\) has the Stein property and \(\mathrm{UMD}^-\), but fails \(\mathrm{UMD}^+\).
\item \(X^*=(\bigoplus_{n\ge1}X_n^*)_{\ell^2}\) has the Stein property and \(\mathrm{UMD}^+\), but fails \(\mathrm{UMD}^-\).
\end{enumerate}
In particular, neither space is UMD. For every \(1<p<\infty\), the Paley--Walsh upper randomisation constant of \(X_n\) at exponent \(p\) and the UMD constant \(\beta_{p,X_n^*}\) of its dual are both comparable to \(\sqrt{\log(n+2)}\), with comparison constants depending only on \(p\). For each such \(p\), the dyadic \(L^p\) Stein constants of the \(X_n\) and the constants \(\alpha_p(X_n)\), \(\alpha_p(X_n^*)\), \(\beta^-_{p,X_n}\), and \(\beta^+_{p,X_n^*}\) are uniformly bounded in \(n\). In particular, both \(X\) and \(X^*\) have Pisier's contraction property \((\alpha)\).
\end{theorem}

The upper randomised inequality on \(X^*\) answers the question posed by Geiss \cite[Problem~4.2]{Geiss}. His formulation uses the Haar functions \(h_k\) on \([0,1)\) in martingale order. For a bounded operator \(T\) on \(E\), the constant \(\rho(T)\) is the least constant in the estimate
\[ \Big(\E_r\Big\|\sum_{j=1}^m r_j\! \sum_{k=k_{j-1}+1}^{k_j}h_k T x_k\Big\|_{L^2(E)}^2\Big)^{1/2} \le \rho(T)\Big\|\sum_{k=1}^{k_m}h_k x_k\Big\|_{L^2(E)} \]
over all vectors \(x_k\) and all subdivisions \(0=k_0<\cdots<k_m\). Geiss constructed an operator on a superreflexive space of type two for which \(\rho(T)<\infty\) but the deterministic Haar transforms have unbounded norms. For identity operators he showed that the ratio of the deterministic Haar constant to \(\rho(I_E)\) can be arbitrarily large. He asked whether a single space could have \(\rho(I_E)<\infty\) and infinite UMD constant. To see why \(E=X^*\) has these properties, take the Haar filtration in which one interval is split at each step. A block of Haar terms is the difference of the conditional means at its two endpoints. The blocks therefore form a martingale difference sequence for the filtration formed by the \(\sigma\)-algebras at times \(k_0,\ldots,k_m\). This gives \(\rho(I_{X^*})\le\beta^+_{2,X^*}\), whereas taking signs constant on each dyadic level already gives unbounded deterministic transforms. Hyt\"onen and Naor \cite[discussion after Corollary~1.5]{HN} conjectured that there exists a \(\mathrm{UMD}^+\) space which fails UMD. Thus \(X^*\) also confirms their conjecture. For the distinction between the Paley--Walsh and general martingale formulations, see \cite[Section~1]{VeraarRUMD} and \cite[Section~2.4]{KLW}.

In a Banach function lattice the Stein property already gives UMD. Indeed Stein implies superreflexivity \cite{NvSR}, hence finite cotype, and the proof of \cite[Theorem~2.4.6]{KLW} uses the dyadic upper martingale inequality only to obtain the Stein estimate, as observed in \cite[Section~3, p.~3]{Nv}.

\subsection{Randomised semigroup increments}
Theorem~\ref{main} gives a dual pair on which upper randomisation behaves differently on the two spaces. We now characterise this inequality in terms of semigroups. On the uniform cube \(\{-1,1\}^d\), the \emph{Walsh character} indexed by \(A\subseteq\{1,\ldots,d\}\) is \(w_A(\omega)=\prod_{i\in A}\omega_i\), with \(w_\varnothing=1\). The \emph{Walsh semigroup} is defined by \(T_t w_A=e^{-t|A|}w_A\). Its negative generator \(W_d\) thus satisfies \(W_dw_A=|A|w_A\). Equivalently, if \(\omega^{(j)}\) is obtained from \(\omega\) by reversing its \(j\)-th sign, then
\[ W_df(\omega)=\frac12\sum_{j=1}^d \big(f(\omega)-f(\omega^{(j)})\big). \]
Indeed, for \(f=w_A\) the \(j\)-th summand, including the factor \(1/2\), is \(w_A(\omega)\) when \(j\in A\) and is zero otherwise. For the Walsh semigroup on Bochner spaces see \cite[Section~3]{NvOU} and \cite[Example~A.10]{Xu}.

On \(\mathbb R^d\) with standard Gaussian measure \(\gamma_d\), the \emph{Ornstein--Uhlenbeck semigroup} is given by
\[ T_t f(x)=\int_{\mathbb R^d} f\big(e^{-t}x+\sqrt{1-e^{-2t}}\,y\big) \,\dd \gamma_d(y),\qquad t\ge0 . \]
Writing \(T_t=e^{-tA_d}\), its negative generator is given on Hermite polynomials by \(A_d=-\Delta+x\cdot\nabla\). In particular, \(A_d H_\nu=|\nu|H_\nu\) for each standard Gaussian Hermite polynomial \(H_\nu\) of multi-index \(\nu\in\mathbb N_0^d\) \cite[Section~7]{NvOU}, \cite[Example~A.9]{Xu}. Both semigroups act as contractions on their respective Bochner spaces. We consider the differences of consecutive values of the orbit of one function.

Fix \(1<p<\infty\). A family of semigroups satisfies the \emph{dimension-free upper estimate for randomised time increments} if there exists a finite constant \(C\ge 0\) such that for every dimension \(d\ge1\), every finite sequence \(0\le t_0<\cdots<t_m\), and every \(f\) in the corresponding \(E\)-valued \(L^p\)-space,
\begin{equation*}\tag{I}\label{intro:increments} \Big(\E_r\Big\|\sum_{j=1}^m r_j (T_{t_{j-1}}-T_{t_j})f\Big\|_{L^p(E)}^p\Big)^{1/p} \le C\|f\|_{L^p(E)} . \end{equation*}
We write \(C_{\mathrm{W},p}(E)\) and \(C_{\mathrm{OU},p}(E)\) for the least constants in \eqref{intro:increments} for the Walsh and Ornstein--Uhlenbeck families, respectively, with value \(+\infty\) if there is no such constant. The second main result is the following.

\begin{theorem}\label{thm:increments}
Let \(E\) be a complex Banach space and let \(1<p<\infty\). For each of the Walsh and Ornstein--Uhlenbeck families separately, \(E\) has \(\mathrm{UMD}^+\) if and only if \eqref{intro:increments} holds on \(L^p(E)\) uniformly over all dimensions and all finite time partitions. In fact,
\[ C_{\mathrm{W},p}(E)=C_{\mathrm{OU},p}(E)=\beta^+_{p,E}. \]
Let \(\Lambda\subseteq(0,\infty)\) have zero as an accumulation point. These equalities remain valid if all partition points are required to lie in \(\Lambda\) and, for the Ornstein--Uhlenbeck semigroup, only dimension one is used. They also hold, with the same restrictions, if \(T_t\) is replaced throughout \eqref{intro:increments} by \((I+tA)^{-1}\), where \(A\) is the corresponding negative generator.
\end{theorem}

The equality of optimal constants uses the \(p\)-th moment over the auxiliary signs in \eqref{intro:increments}, as in the definition of \(\beta^+_{p,E}\). If one takes the second moment over the signs instead, the Kahane--Khintchine inequalities in the Banach space \(L^p(E)\) give an equivalent estimate, with comparison constants depending only on \(p\). In the last part of the theorem we may, for instance, take \(\Lambda=\{2^{-k}:k\ge1\}\) and use arbitrary finite subsets of \(\Lambda\), listed in increasing order. The freedom to skip intermediate times allows us to associate a different time scale with each martingale difference. The proof is given in Section~\ref{sec:increments}.

\section{The tree spaces and the branch martingale}\label{sec:tree}
The underlying vector space of \(X_n\) is the space of complex measures on the leaves of a binary tree of depth \(n\). We shall use two ways of measuring the size of such a measure. Total variation adds the moduli of the leaf masses. The Hilbert norm defined below first adds the masses within each node, so masses of opposite sign can cancel. The norm of \(X_n\) combines these two norms at finitely many scales.

Fix \(n\ge1\). The leaves are the \(2^n\) sign sequences \(v=(v_1,\ldots,v_n)\) in \(L_n=\{-1,1\}^n\). A \emph{node of depth \(k\)} consists of the leaves with the same prefix \(a=(a_1,\ldots,a_k)\), that is,
\[ I(a)=\{v\in L_n:\,v_1=a_1,\ldots,v_k=a_k\}, \qquad 0\le k\le n. \]
The empty prefix gives the \emph{root} \(L_n\), and \(I(v)=\{v\}\) at depth \(n\). For \(k<n\), the \emph{children} \(I(a,-1)\) and \(I(a,1)\) partition their parent \(I(a)\) and are each other's \emph{siblings}. The \emph{ancestors} of \(v\) are the nodes containing \(v\), including \(\{v\}\) itself. Write \(\D_n\) for all nodes.

We identify \(x=(x_v)_{v\in L_n}\) with the complex measure assigning mass \(x_v\) to \(v\). Its \emph{total variation} is \(\|x\|_1=\sum_v|x_v|\). Its mass on \(I\) and its \emph{tree Hilbert norm} are
\[ m_I(x)=\sum_{v\in I}x_v,\qquad \|x\|_{H_n}^2=\sum_{I\in\D_n}|m_I(x)|^2 . \]
This is the Hilbert norm induced by the linear map \(x\mapsto(m_I(x))_{I\in\D_n}\) into \(\ell^2(\D_n)\). The map is injective, since \(m_{\{v\}}(x)=x_v\) at every leaf. For example, take \(n=2\), write \(+\) and \(-\) for \(1\) and \(-1\), and let \(e_v\) denote unit mass at \(v\). The leaves \(++\) and \(+-\) have common parent \(I(+)\). Both \(e_{++}+e_{+-}\) and \(e_{++}-e_{+-}\) have total variation two. For their squared Hilbert norms, the contributions from the root, its children and the leaves are
\[ \|e_{++}+e_{+-}\|_{H_2}^2=4+4+2=10,\qquad \|e_{++}-e_{+-}\|_{H_2}^2=0+0+2=2 . \]
More generally, suppose that two distinct leaves \(v,w\) have a common prefix of length \(\ell\) and differ at the next sign. Up to depth \(\ell\) every node has mass zero for \(e_v-e_w\). At each of the remaining \(n-\ell\) depths one node has mass \(1\) and another has mass \(-1\). Thus \(\|e_v-e_w\|_{H_n}^2=2(n-\ell)\), although \(\|e_v-e_w\|_1=2\) for every such pair.

In general, the nodes at depth \(k\) partition \(L_n\), and therefore
\[ \sum_{\depth I=k}|m_I(x)|^2 \le \Bigl(\sum_{\depth I=k}|m_I(x)|\Bigr)^2 \le \Bigl(\sum_{v\in L_n}|x_v|\Bigr)^2 . \]
There are \(N=n+1\) depths, counting the root. Summing over them gives \(\|x\|_{H_n}\le\sqrt N\|x\|_1\). For a point mass \(e_v\) each level contributes exactly one to the square of the norm, so equality holds.

For \(1\le t\le\sqrt N\), let \(E_n(t)\) be the space of leaf measures with the \emph{sum norm}
\[ \|x\|_{E_n(t)} =\inf_{x=y+z}\big(t\|y\|_1+\|z\|_{H_n}\big). \]
The infimum is over pairs of measures on the same leaves. This formula defines a norm: the triangle inequality follows by adding decompositions, and the bound
\[ \|x\|_2\le \|y\|_2+\|z\|_2 \le t\|y\|_1+\|z\|_{H_n} \qquad(x=y+z) \]
ensures that it is positive definite. Here \(\|\cdot\|_2\) denotes the Euclidean norm on the leaf masses, which is dominated by \(\|\cdot\|_{H_n}\) because the leaf terms occur in its definition. At any scale \(1\le t\le\sqrt N\) the two decompositions \(x=x+0\) and \(x=0+x\) give \(\|x\|_{E_n(t)}\le\min\{t\|x\|_1,\|x\|_{H_n}\}\). There is also a lower bound in terms of the Hilbert norm. Indeed, for every \(x=y+z\),
\[ \frac{t}{\sqrt N}\|x\|_{H_n} \le \frac{t}{\sqrt N}\big(\|y\|_{H_n}+\|z\|_{H_n}\big) \le t\|y\|_1+\|z\|_{H_n}. \]
In the last step we used \(\|y\|_{H_n}\le\sqrt N\|y\|_1\) and \(t\le\sqrt N\). Taking the infimum over decompositions shows that the norms of \(E_n(t)\) increase from \(\|\cdot\|_{E_n(1)}\) to \(\|\cdot\|_{H_n}\) as \(t\) increases from \(1\) to \(\sqrt N\); monotonicity follows directly from the definition. For a point mass the bounds coincide at every scale. Since \(\|e_v\|_{H_n}=\sqrt N\) and \(\|e_v\|_1=1\), we obtain \(\|e_v\|_{E_n(t)}=t\).

We use the scales obtained by successively dividing \(\sqrt N\) by \(\sqrt 2\) as long as the result is at least one. More precisely, let \(b_n=\lfloor\log_2 N\rfloor\) and put
\[ t_k=\sqrt{N\,2^{-k}}\quad(0\le k\le b_n),\qquad \|x\|_{X_n}=\Bigl(\frac1{b_n+1} \sum_{k=0}^{b_n}\|x\|_{E_n(t_k)}^2\Bigr)^{1/2}. \]
Thus \(1\le t_{b_n}<\sqrt2\) and \(t_0=\sqrt N\). This is a norm, being the normalised \(\ell^2\)-sum of finitely many norms on the same vector space. The equal weights serve two purposes. They give a point mass a norm of order \(\sqrt{N/(1+\log N)}\), and they allow us to compare operators at different scales by counting how many indices are assigned to each scale (Lemma~\ref{scale}).

Indeed, since \(\|e_v\|_{E_n(t)}=t\), the common norm \(M_n\) of the point masses is given exactly by
\[ M_n^2=\frac{N}{b_n+1}\sum_{k=0}^{b_n}2^{-k} =\frac{N(2-2^{-b_n})}{b_n+1} \asymp\frac{N}{1+\log N}. \]
Here the finite geometric sum lies between one and two, and \(b_n\le \log_2 N<b_n+1\). Averaging the squares of the two bounds \((t_k/\sqrt N)\|x\|_{H_n}\le\|x\|_{E_n(t_k)}\le\|x\|_{H_n}\) gives
\begin{equation}\label{branch:comparison} \frac{M_n}{\sqrt N}\|x\|_{H_n}\le\|x\|_{X_n}\le\|x\|_{H_n}. \end{equation}
The space in Theorem~\ref{main} is \(X=(\bigoplus_{n\ge1}X_n)_{\ell^2}\). Its elements are the sequences of leaf measures \(x=(x^{(n)})_{n\ge1}\) for which \(\|x\|_X^2=\sum_{n\ge1}\|x^{(n)}\|_{X_n}^2<\infty\).

\subsection{A martingale with a large randomised transform}
Let \(\omega=(\omega_1,\ldots,\omega_n)\) be uniformly distributed on a second copy of \(L_n\). The variable \(\omega\) specifies a point in the probability space of the martingale. At each such point the value of the martingale is a measure on \(L_n\), and \(v\) denotes a leaf at which we evaluate this measure. The terminal value of the \emph{branch martingale} is the measure \(f(\omega)=e_\omega\), as in Geiss \cite[Section~3, before Lemma~3.3]{GeissBranch}. At time \(j\) only the first \(j\) signs of \(\omega\) are known. Write \(I_j=I(\omega_1,\ldots,\omega_j)\), with \(I_0=L_n\). Each of the \(2^{n-j}\) leaves in \(I_j\) is then equally likely to be the terminal leaf. Consequently the conditional mean is
\[ f_j(\omega)=E_jf(\omega)=2^{j-n}\sum_{v\in I_j}e_v . \]
The parent \(I_{j-1}\) splits into \(I_j\) and its sibling \(S_j\). Passing from \(f_{j-1}\) to \(f_j\) doubles the mass at each leaf of \(I_j\) and removes the mass at each leaf of \(S_j\). Thus the difference \(d_j=f_j-f_{j-1}\) has total mass \(1/2\) on \(I_j\) and \(-1/2\) on \(S_j\). The differences sum to \(f-f_0\). In their randomised sum we multiply them by independent Rademacher variables \(\varepsilon_1,\ldots,\varepsilon_n\), independent also of \(\omega\).

\begin{proposition}\label{branch}
For every \(1<p<\infty\), the branch martingale satisfies
\[ \Big(\E_{\omega,\varepsilon}\Big\|\sum_{j=1}^n\varepsilon_jd_j \Big\|_{X_n}^p\Big)^{1/p}\ge \sqrt n/2,\qquad \|f-f_0\|_{L^p(X_n)}\le 2M_n . \]
On arbitrary filtrations \(\beta_{p,X_n}\lesssim_p\sqrt{\log(n+2)}\).
\end{proposition}

\begin{proof}
The useful observation is that the siblings \(S_1,\ldots,S_n\) are pairwise disjoint. Indeed, if \(i<j\), then \(S_j\subseteq I_i\), whereas \(S_i\) is disjoint from \(I_i\). For fixed \(\omega\) we therefore have
\[ \sum_{j=1}^n |m_{S_j}(y)|\le \|y\|_1,\qquad \sum_{j=1}^n |m_{S_j}(z)|\le \sqrt n\,\|z\|_{H_n}. \]
The second inequality follows from the Cauchy--Schwarz inequality, since the squares of all these masses occur in the definition of the tree Hilbert norm. Applying the two inequalities to an arbitrary decomposition \(x=y+z\) and taking the infimum, we obtain
\[ \frac1{\sqrt n}\sum_{j=1}^n |m_{S_j}(x)| \le \|x\|_{E_n(1)}\le \|x\|_{X_n}. \]
Now let \(g=\sum_{i=1}^n\varepsilon_i d_i(\omega)\). On the sibling \(S_j\) the measure \(f_{j-1}(\omega)\) has mass \(1/2\) and \(f_j(\omega)\) has mass zero. Hence
\[ \E_\varepsilon |m_{S_j}(g)| \ge \big|\E_\varepsilon\varepsilon_j m_{S_j}(g)\big| =|m_{S_j}(d_j(\omega))|=\tfrac12. \]
Summation gives \(\E_\varepsilon\|g\|_{X_n}\ge\sqrt n/2\) for every \(\omega\). Averaging in \(\omega\) and using the domination of the \(L^1\)-norm by the \(L^p\)-norm proves the first assertion.

For the unrandomised sum we know that \(\|f(\omega)\|_{X_n}=M_n\) at every leaf. By convexity, \(\|f_0\|_{X_n}=\|\E f\|_{X_n}\le M_n\), so \(\|f(\omega)-f_0\|_{X_n}\le 2M_n\) for every \(\omega\). This gives the same bound in \(L^p(X_n)\).

For the upper estimate, each \(H_n\) embeds isometrically in the fixed Hilbert space \(\ell^2\). Orthogonality of martingale differences gives \(\beta_{2,\ell^2}=1\), so exponent independence of the UMD property gives \(\beta_{p,\ell^2}<\infty\). For any finite \(X_n\)-valued martingale difference sequence and any deterministic signs \(s_j\), the norm comparison \eqref{branch:comparison} therefore gives
\[ \Big\|\sum_j s_j d_j\Big\|_{L^p(X_n)} \le \Big\|\sum_j s_j d_j\Big\|_{L^p(H_n)} \le \beta_{p,\ell^2}\Big\|\sum_j d_j\Big\|_{L^p(H_n)} \le \beta_{p,\ell^2}\frac{\sqrt N}{M_n} \Big\|\sum_j d_j\Big\|_{L^p(X_n)} . \]
The formula for \(M_n\) gives \(\sqrt N/M_n\asymp\sqrt{\log(n+2)}\).
\end{proof}

For the branch martingale the ratio of \(\|\sum_j\varepsilon_j d_j\|_{L^p_{\omega,\varepsilon}(X_n)}\) to \(\|f-f_0\|_{L^p_\omega(X_n)}\) is consequently at least a constant times \(\sqrt n/M_n\asymp\sqrt{\log(n+2)}\), since \(N=n+1\le2n\). Thus this one Paley--Walsh martingale already attains the order of the upper bound for arbitrary deterministic transforms.

\subsection{Averaging the estimates over the scales}
The comparison with \(H_n\) gives a bound that grows with \(n\). For a uniform operator bound we use the following property of the average defining \(X_n\).

\begin{lemma}\label{scale}
Let \(S:L^2(\Omega_1;H_n)\to L^2(\Omega_2;H_n)\) be a linear contraction, where \(\Omega_1,\Omega_2\) are probability spaces. Suppose that, for some integer \(a\ge1\) and for all \(1\le t\le\sqrt N\), with \(D=\sqrt N/t\), we have
\[ \|SF\|_{L^2(\Omega_2;E_n(t))} \le C tD^{1-1/a}\|F\|_{L^2(\Omega_1;\ell^1(L_n))}. \]
Then \(\|SF\|_{L^2(\Omega_2;X_n)} \le\sqrt a\,(C+1)\|F\|_{L^2(\Omega_1;X_n)}\).
\end{lemma}

\begin{proof}
For \(0\le k\le b_n\) we put \(i=\lfloor k/a\rfloor\). At \(t=t_k\) we have \(D=2^{k/2}\), so
\[ t_kD^{1-1/a}=\sqrt N\,2^{-k/(2a)} \le\sqrt N\,2^{-i/2}=t_i . \]
For simple \(F\) we choose a decomposition \(F=U+V\) on each of its level sets such that \(t_i\|U\|_1+\|V\|_{H_n}=\|F\|_{E_n(t_i)}\). The infimum is attained since, for fixed \(x\), the continuous function \(y\mapsto t_i\|y\|_1+\|x-y\|_{H_n}\) tends to infinity as \(\|y\|_1\) tends to infinity in this finite-dimensional space. Applying the hypothesis to \(U\) and contractivity to \(V\) gives
\[ \|SF\|_{L^2(E_n(t_k))} \le C t_i\|U\|_{L^2(\ell^1(L_n))}+\|V\|_{L^2(H_n)} \le (C+1)\|F\|_{L^2(E_n(t_i))}. \]
Each \(i\) occurs for at most \(a\) indices \(k\). Squaring and averaging in \(k\) proves the result for simple functions. The general case follows by density and \eqref{branch:comparison}.
\end{proof}

All implicit constants below are absolute unless a dependence is indicated. In particular they are independent of the depth \(n\) of the tree defining \(H_n\), of the filtration on the probability space, of the number of auxiliary random variables, and of the scale \(t\).

\section{A square function on the dual tree space}\label{sec:end}

The lower bound in Proposition~\ref{branch} was obtained by following one branch of the tree. For the upper bound on the dual space we shall have to estimate the maximum over all branches. It will be important to distinguish between two maxima. For a sequence \(d_1,\ldots,d_m\) of functions on the leaves, they are
\[ \max_{v\in L_n}\Big(\sum_j|d_j(v)|^2\Big)^{1/2} \quad\text{and}\quad \max_{v\in L_n}\Big|\sum_j\eta_jd_j(v)\Big|, \]
where the \(\eta_j\) are independent signs. When the \(d_j\) are martingale differences, we shall estimate the first maximum by following the conditional distribution of a leaf at which it is attained. We then pass to the second maximum by estimating successive differences along the edges of the tree.

\subsection{The dual Hilbert norm}

We identify the dual of the space of leaf measures with the space of functions on \(L_n\) by the bilinear pairing \(\langle x,g\rangle=\sum_v x_v g(v)\). The dual norm of the sum norm is given by
\begin{equation}\label{eq:dual-sum} \|g\|_{E_n(t)^*} =\max\{t^{-1}\|g\|_\infty,\|g\|_{H_n^*}\}. \end{equation}
Indeed, testing on the two decompositions with one term zero gives the lower bound. Conversely, for \(x=y+z\) we have
\[ |\langle x,g\rangle| \le\|y\|_1\|g\|_\infty+\|z\|_{H_n}\|g\|_{H_n^*}. \]
Taking the infimum over the decompositions gives the reverse bound.

For each node \(I\) we denote its parent by \(I^-\), adjoining a parent to the root and assigning it the value zero. An extension \(u\) of \(g\) assigns a complex number \(u_I\) to each node, with \(u_{\{v\}}=g(v)\). We claim that
\begin{equation}\label{eq:dirichlet} \|g\|_{H_n^*}^2 =\min_{u\text{ extending }g}\sum_{I\in\D_n}|u_I-u_{I^-}|^2 . \end{equation}
In fact, the map \(x\mapsto(m_I(x))_I\) is an isometry of \(H_n\) into \(\ell^2(\D_n)\). By the Hahn--Banach theorem, a functional \(g\) on its range has an extension of the same norm, represented by coefficients \(c_I\) with \(\sum_I|c_I|^2=\|g\|_{H_n^*}^2\). Testing on \(e_v\) gives \(g(v)=\sum_{I\ni v}c_I\). Thus we may take \(u_I=\sum_{J\supseteq I}c_J\), so that \(u_I-u_{I^-}=c_I\). Conversely, for any extension the differences \(u_I-u_{I^-}\) represent \(g\), by telescoping on each branch. This proves \eqref{eq:dirichlet}.

For a finite sequence of functions we take a minimising extension of each of them. If \(u_I\) denotes the vector of their values at \(I\), then
\begin{equation}\label{eq:tree-max} \max_{I\in\D_n}\|u_I\|_2 \le \max_{v\in L_n}\|u_{\{v\}}\|_2 . \end{equation}
Indeed, if \(I\) has children \(I_1,I_2\), the only terms in the sum of the energies that depend on \(u_I\) are
\[ \|u_I-u_{I^-}\|_2^2+\|u_I-u_{I_1}\|_2^2+\|u_I-u_{I_2}\|_2^2 . \]
This expression is minimised at \(u_I=(u_{I^-}+u_{I_1}+u_{I_2})/3\), as is seen by completing the square. If the norm attains its maximum at an interior node, it must attain the same maximum at both children, and hence at a leaf.

Two consequences of \eqref{eq:dirichlet} will be used below. Since a branch contains \(N=n+1\) nodes, the Cauchy--Schwarz inequality gives
\[ \|g\|_\infty\le\sqrt N\,\|g\|_{H_n^*}. \]
Moreover, if \(u\) is a minimising extension of \(g\), then \((|u_I|^2)_I\) extends \(|g|^2\). By \eqref{eq:tree-max},
\[ \big||u_I|^2-|u_{I^-}|^2\big| \le 2\|g\|_\infty |u_I-u_{I^-}|. \]
Squaring and summing yields
\begin{equation}\label{eq:tree-square} \big\||g|^2\big\|_{H_n^*} \le 2\|g\|_\infty\|g\|_{H_n^*} \le 2\sqrt N\,\|g\|_{H_n^*}^2 . \end{equation}

\subsection{The maximum of the square functions}

Let \((\mathcal F_j)_{j=0}^m\), \(m\ge1\), be a finite filtration on an arbitrary probability space \(\Omega\). As before, we write \(E_j=\E(\cdot\mid\mathcal F_j)\) and \(D_j=E_j-E_{j-1}\). We fix \(1\le t\le\sqrt N\) and put \(D=\sqrt N/t\).

\begin{proposition}\label{prop:leaf-square}
For every \(f\in L^2(\Omega;E_n(t)^*)\) we have
\begin{equation}\label{eq:leaf-square} \Big(\E\max_{v\in L_n}\sum_{j=1}^m |D_j f(v)|^2\Big)^{1/2} \lesssim tD^{2/3}\|f\|_{L^2(\Omega;E_n(t)^*)}. \end{equation}
Here \(D_j f(v)\) denotes the value at \(v\) of the random function \(D_j f\).
\end{proposition}

\begin{proof}
We write \(f_j=E_j f\), \(d_j=D_j f\), and
\[ w_j=\max_{0\le i\le j}\|f_i\|_\infty^2 . \]
By Doob's inequality applied to \(E_j\|f\|_\infty\),
\begin{equation}\label{eq:w-est} \E w_m\le4\E\|f\|_\infty^2 . \end{equation}
For each \(\omega\) we choose the first leaf \(\sigma\), in lexicographic order, at which \(\sum_j|d_j(v)|^2\) is maximal. This choice is \(\mathcal F_m\)-measurable. The conditional distributions \(p_j=E_j e_\sigma\) form a martingale of probability measures on \(L_n\). Since \(|d_j|^2\) is \(\mathcal F_j\)-measurable,
\begin{equation}\label{eq:choice-leaf} \E\max_v\sum_j|d_j(v)|^2 =\sum_j\E\langle e_\sigma,|d_j|^2\rangle =\sum_j\E\langle p_j,|d_j|^2\rangle . \end{equation}

If the same probability were used at every step, the sum on the right would telescope after taking expectations, by the scalar martingale identity
\[ E_{j-1}|d_j|^2=E_{j-1}|f_j|^2-|f_{j-1}|^2 . \]
To retain the benefit of this identity, we keep the probability fixed until its distance from \(p_j\) exceeds a number \(R>0\). More precisely, we put \(q_0=p_0\) and define successively
\[ A_j=\{\|p_j-q_{j-1}\|_{H_n}>R\},\qquad q_j=\one_{A_j}p_j+\one_{A_j^c}q_{j-1}. \]
Each \(q_j\) is an \(\mathcal F_j\)-measurable probability and \(\|p_j-q_j\|_{H_n}\le R\).

Every change of probability will contribute an error bounded by a constant times \(w_j\). To sum these errors even for unbounded \(f\), we shall prove that
\begin{equation}\label{eq:changes} \E\sum_{j=1}^m\one_{A_j}w_j \le (2+N/R^2)\E w_m . \end{equation}
To prove \eqref{eq:changes}, we compare the squared distance of \(p_j\) from zero with its squared distance from \(q_j\). We put
\[ U_j=\|p_j\|_{H_n}^2-\|p_j-q_j\|_{H_n}^2 . \]
If we had kept \(q_{j-1}\) at time \(j\), the difference would have been \(2(p_j,q_{j-1})_{H_n}-\|q_{j-1}\|_{H_n}^2\), where the inner product is taken on the real space of real measures. Its conditional expectation at time \(j-1\) equals \(U_{j-1}\). On \(A_j\), replacing \(q_{j-1}\) by \(p_j\) increases this difference by \(\|p_j-q_{j-1}\|_{H_n}^2\). Consequently
\[ E_{j-1}(U_j-U_{j-1}) =E_{j-1}\big(\one_{A_j}\|p_j-q_{j-1}\|_{H_n}^2\big) \ge R^2 E_{j-1}\one_{A_j}. \]
We have \(-R^2\le U_j\le N\), since \(p_j\) is a probability. Multiplying by \(w_{j-1}\), taking expectations and summing by parts, we find
\begingroup\compactmath
\begin{align*}
  R^2\E\sum_{j=1}^m\one_{A_j}w_{j-1} &\le \E\sum_{j=1}^m w_{j-1}(U_j-U_{j-1})\\
  &=\E\Big[w_{m-1}(U_m+R^2)-w_0(U_0+R^2) -\sum_{j=1}^{m-1}(w_j-w_{j-1})(U_j+R^2)\Big]\\
  &\le (N+R^2)\E w_m .
\end{align*}
\endgroup
In the last step we used that the \(w_j\) are increasing. To pass from \(w_{j-1}\) to \(w_j\) we observe that
\[ \sum_j\one_{A_j}(w_j-w_{j-1})\le w_m-w_0\le w_m . \]
Dividing the preceding estimate by \(R^2\) and adding \(\E w_m\) proves \eqref{eq:changes}.

We return to \eqref{eq:choice-leaf}. On \(A_j^c\) we use \eqref{eq:tree-square} to obtain
\[ \big|\langle p_j-q_{j-1},|d_j|^2\rangle\big| \le 2R\sqrt N\,\|d_j\|_{H_n^*}^2 . \]
On \(A_j\) the same absolute value is at most \(\|d_j\|_\infty^2\le4w_j\), since both probabilities integrate \(|d_j|^2\) to a number in \([0,\|d_j\|_\infty^2]\). For the term with \(q_{j-1}\), the scalar martingale identity and summation by parts give
\begin{align*}
  \sum_j\E\langle q_{j-1},|d_j|^2\rangle &=\sum_j\E\langle q_{j-1},|f_j|^2-|f_{j-1}|^2\rangle\\
  &=\E\langle q_m,|f_m|^2\rangle-\E\langle q_0,|f_0|^2\rangle +\sum_j\E\langle q_{j-1}-q_j,|f_j|^2\rangle\\
  &\le \E w_m+\E\sum_j\one_{A_j}w_j .
\end{align*}
Indeed, \(q_{j-1}=q_j\) off \(A_j\), and on \(A_j\) the two averages of \(|f_j|^2\) belong to \([0,w_j]\).

Substitution into \eqref{eq:choice-leaf} gives
\[ \E\max_v\sum_j|d_j(v)|^2 \le \E w_m+5\E\sum_j\one_{A_j}w_j +2R\sqrt N\sum_j\E\|d_j\|_{H_n^*}^2 . \]
The last sum is at most \(\E\|f\|_{H_n^*}^2\) by orthogonality in the Hilbert space \(L^2(\Omega;H_n^*)\). Hence \eqref{eq:w-est} and \eqref{eq:changes} give
\begin{equation}\label{eq:prebalance} \E\max_v\sum_j|d_j(v)|^2 \lesssim (1+N/R^2)\E\|f\|_\infty^2 +R\sqrt N\,\E\|f\|_{H_n^*}^2 . \end{equation}
By \eqref{eq:dual-sum}, to minimise the bound in \eqref{eq:prebalance} up to a numerical constant we balance \(Nt^2/R^2\) and \(R\sqrt N\). For \(R=\sqrt N\,D^{-2/3}\) both equal \(t^2D^{4/3}\). Since \(D\ge1\), this proves \eqref{eq:leaf-square}.
\end{proof}

\subsection{The maximum of the randomised sums}

We next prove a deterministic estimate for functions on the leaves. The random variables in this estimate need not be independent. This will allow us to use it a second time for double Rademacher sums.

\begin{lemma}\label{lem:power}
Let \(q\ge2\) be an integer. Suppose that the complex random variables \(\theta_1,\ldots,\theta_m\) satisfy
\[ \Big\|\sum_j c_j\theta_j\Big\|_{L^{2q}} \le K_q\Big(\sum_j|c_j|^2\Big)^{1/2} \]
for all complex scalars \(c_j\). For functions \(g_1,\ldots,g_m\) on \(L_n\) we put
\[ A=\max_{v\in L_n}\Big(\sum_j|g_j(v)|^2\Big)^{1/2},\qquad B=\Big(\sum_j\|g_j\|_{H_n^*}^2\Big)^{1/2}. \]
Then
\begin{equation}\label{eq:power} \Big(\E_\theta\Big\|\sum_j\theta_jg_j\Big\|_\infty^2\Big)^{1/2} \le 2K_q\, A^{1-1/q}(\sqrt N B)^{1/q}. \end{equation}
\end{lemma}

\begin{proof}
For each \(j\) we take a minimising extension of \(g_j\) in \eqref{eq:dirichlet}. Writing \(u_I=(u_{I,j})_j\) for the vector of values at \(I\), we have
\[ \max_I\|u_I\|_2\le A,\qquad \sum_I\|u_I-u_{I^-}\|_2^2=B^2 . \]
The first inequality is \eqref{eq:tree-max}. We now put \(Y_I=\sum_j\theta_j u_{I,j}\). On the branch ending at \(v\) we telescope the \(q\)-th powers of the moduli. Since the value above the root is zero, the Cauchy--Schwarz inequality gives
\[ |Y_{\{v\}}|^{2q} =\Big|\sum_{I\ni v}(|Y_I|^q-|Y_{I^-}|^q)\Big|^2 \le N\sum_{I\in\D_n}\big||Y_I|^q-|Y_{I^-}|^q\big|^2 . \]
The right-hand side is independent of \(v\). This is the reason for taking powers before estimating the maximum.

For complex numbers \(a,b\) we have
\[ \big||a|^q-|b|^q\big| \le q\,|a-b|\max\{|a|,|b|\}^{q-1}. \]
By H\"older's inequality and the hypothesis,
\[ \compactmath \big\||Y_I|^q-|Y_{I^-}|^q\big\|_{L^2} \le q\|Y_I-Y_{I^-}\|_{L^{2q}} \|\max\{|Y_I|,|Y_{I^-}|\}\|_{L^{2q}}^{q-1} \le \sqrt2\,q K_q^q A^{q-1}\|u_I-u_{I^-}\|_2 . \]
Here the \(2q\)-th moment of the maximum is at most the sum of the two \(2q\)-th moments. Squaring, summing over \(I\), and using the estimate along the branches gives
\[ \E_\theta\max_v|Y_{\{v\}}|^{2q} \le 2q^2 K_q^{2q} A^{2q-2} N B^2 . \]
The result follows by taking \(2q\)-th roots, since \((2q^2)^{1/(2q)}\le2\) and \(\|\cdot\|_2\le\|\cdot\|_{2q}\) on a probability space.
\end{proof}

For independent Rademacher or Steinhaus variables we may take \(K_q=\sqrt{2q}\). Indeed, in the expansion of \(\E|\sum_j c_j\theta_j|^{2q}\) a term can be nonzero only if each index occurs an even number of times. For Steinhaus variables each index must occur equally often in the conjugated and unconjugated factors. We may therefore bound the sum of the moduli of the surviving terms by summing over all pairings of the \(2q\) positions and requiring equal indices within each pair. A fixed pairing contributes \((\sum_j|c_j|^2)^q\), and the number of pairings is \(1\cdot3\cdots(2q-1)\le(2q)^q\).

\begin{theorem}\label{syn:endpoint}
Let \(\eta_1,\ldots,\eta_m\) be independent Rademacher or Steinhaus variables, independent of \(\Omega\). For every finite filtration on \(\Omega\) we have
\begin{equation}\label{eq:dual-endpoint} \Big(\E_{\omega,\eta}\Big\|\sum_j\eta_j D_j f\Big\|_\infty^2\Big)^{1/2} \lesssim tD^{2/3}\sqrt{\log(eD)}\,\|f\|_{L^2(\Omega;E_n(t)^*)}. \end{equation}
In particular the factor on the right may be replaced by \(CtD^{3/4}\).
\end{theorem}

\begin{proof}
For fixed \(\omega\) we apply Lemma~\ref{lem:power} to \(g_j=D_j f(\omega)\). With the notation of the lemma, Proposition~\ref{prop:leaf-square} and Hilbert space orthogonality give, respectively,
\[ \|A\|_{L^2_\omega}\lesssim tD^{2/3}\|f\|_{L^2(E_n(t)^*)},\qquad \|B\|_{L^2_\omega}\le\|f\|_{L^2(H_n^*)}\le\|f\|_{L^2(E_n(t)^*)}. \]
Taking \(L^2\)-norms in \(\omega\) in \eqref{eq:power} and applying H\"older's inequality, we obtain
\[ \compactmath \Bigl(\mathop{\E}_{\omega,\eta}\Bigl\|\sum_j\eta_j D_j f\Bigr\|_\infty^2\Bigr)^{1/2} \le 2\sqrt{2q}\,\|A\|_2^{1-1/q}(\sqrt N\|B\|_2)^{1/q} \lesssim \sqrt q\,tD^{2/3+1/(3q)}\|f\|_{L^2(E_n(t)^*)}. \]
For \(q=\max\{2,\lceil\log D\rceil\}\) we have \(D^{1/(3q)}\le e^{1/3}\) and \(q\le2\log(eD)\). This proves \eqref{eq:dual-endpoint}. The last assertion follows directly by taking \(q=4\), which suffices for Theorem~\ref{main}.
\end{proof}

\subsection{The passage to the sum of the scales}

For \(F\in L^2_{\omega,\eta}(H_n)\) we write \(\widehat F_j=\E_\eta(\overline{\eta_j}F)\) and define
\[ \mathcal S F=\sum_j D_j\widehat F_j . \]
Under our bilinear pairing we have
\begin{equation}\label{dual:pair} \E_\omega\langle \mathcal S F,f\rangle =\E_{\omega,\eta}\Big\langle F,\sum_j\overline{\eta_j}D_j f\Big\rangle . \end{equation}
Indeed, for each conditional expectation we have \(\E\langle E_j h,f\rangle=\E\langle E_j h,E_j f\rangle =\E\langle h,E_j f\rangle\). Taking differences and integrating in the auxiliary variables gives \eqref{dual:pair}. Conjugating all the auxiliary variables preserves their joint distribution. By the duality of the finite-dimensional range spaces and Theorem~\ref{syn:endpoint} it follows that
\begin{equation}\label{dual:global} \|\mathcal S F\|_{L^2_\omega(E_n(t))} \lesssim tD^{2/3}\sqrt{\log(eD)} \,\|F\|_{L^2_{\omega,\eta}(\ell^1(L_n))}. \end{equation}
For \(q=4\) the same argument gives the factor \(CtD^{3/4}\). On the Hilbert space, orthogonality of the martingale differences and Bessel's inequality in the auxiliary variables give
\begin{equation}\label{dual:hilbert} \|\mathcal S F\|_{L^2_\omega(H_n)}^2 =\sum_j\|D_j\widehat F_j\|_{L^2_\omega(H_n)}^2 \le\sum_j\|\widehat F_j\|_{L^2_\omega(H_n)}^2 \le\|F\|_{L^2_{\omega,\eta}(H_n)}^2 . \end{equation}
By \eqref{dual:global} with the factor \(CtD^{3/4}\), \eqref{dual:hilbert}, and Lemma~\ref{scale} with \(a=4\), we have
\begin{equation}\label{all:bounds} \|\mathcal S F\|_{L^2_\omega(X_n)} \le K\|F\|_{L^2_{\omega,\eta}(X_n)} . \end{equation}
The constant \(K\) is absolute.

\section{The randomised inequalities on the space and its dual}\label{sec:finish}

\subsection{The two converse implications}
\begin{proof}[Proof of the martingale and Stein assertions of Theorem~\ref{main}]
The dual of \(X\) is the \(\ell^2\)-sum of the dual spaces \(X_n^*\), with pairing
\[ \langle x,x^*\rangle=\sum_n\langle x^{(n)},x^{*(n)}\rangle . \]
On a finite subsum the norm is \((\sum_n\|x^{*(n)}\|^2)^{1/2}\). The Cauchy--Schwarz inequality gives the upper bound. Equality follows by taking \(x^{(n)}\) to be a norming unit vector multiplied by \(\|x^{*(n)}\|\), then normalising the resulting vector. Restricting any functional on \(X\) to the successive finite subsums therefore gives a sequence in this dual sum. Conversely, every such sequence defines a functional on \(X\) by this pairing, and finite sequences are dense in \(X\). The same identification on the bidual gives reflexivity of \(X\), since each \(X_n\) is finite dimensional.

We take independent Rademacher variables \(\eta_j\). By \eqref{dual:pair} and \eqref{all:bounds}, for \(f\in L^2(\Omega;X_n^*)\) we have
\[ \Big|\E_{\omega,\eta}\Big\langle F,\sum_j\eta_j D_j f\Big\rangle\Big| \le K\|F\|_{L^2_{\omega,\eta}(X_n)}\|f\|_{L^2_\omega(X_n^*)}. \]
Taking the supremum over \(F\) of norm at most one gives the corresponding bound for the \(L^2_{\omega,\eta}(X_n^*)\)-norm of the randomised sum. Indeed, the integral pairing identifies \(L^2(X_n^*)\) isometrically with the dual of \(L^2(X_n)\), since \(X_n\) is finite dimensional. For a martingale difference sequence \((d_j)\) we take \(f=\sum_jd_j\). Then \(D_j f=d_j\), so this gives \(\beta^+_{2,X_n^*}\le K\).

The same estimate \eqref{all:bounds} gives the lower inequality on \(X_n\) directly. For \(X_n\)-valued martingale differences \(d_j\) we put \(F=\sum_j\eta_jd_j\). Orthogonality in \(\eta\) gives \(\widehat F_j=d_j\). Since \(D_jd_j=d_j\), we have \(\mathcal S F=\sum_jd_j\), and therefore
\[ \Big\|\sum_jd_j\Big\|_{L^2_\omega(X_n)} \le K\Big\|\sum_j\eta_jd_j\Big\|_{L^2_{\omega,\eta}(X_n)} . \]
This proves \(\beta^-_{2,X_n}\le K\). Both bounds hold for arbitrary finite filtrations.

For any \(\ell^2\)-sum \(Y=(\bigoplus_n Y_n)_{\ell^2}\), Tonelli's theorem gives the identity
\[ \|F\|_{L^2(Y)}^2=\E\sum_n\|F^{(n)}\|_{Y_n}^2 =\sum_n\|F^{(n)}\|_{L^2(Y_n)}^2 . \]
For either direct sum, if \(\pi_n\) is the coordinate projection and \(A\in\mathcal F_j\), then \(\int_A\pi_n E_jh=\pi_n\int_A E_jh=\pi_n\int_A h=\int_A\pi_n h\). Thus \(\pi_n E_jh=E_j\pi_n h\). Consequently the coordinates \(d_j^{(n)}\) are again martingale differences. In the dual sum, Tonelli's theorem gives
\[ \compactmath \E_{\omega,\eta}\Bigl\|\sum_j\eta_jd_j\Bigr\|_{X^*}^2 =\sum_n\E_{\omega,\eta}\Bigl\|\sum_j\eta_jd_j^{(n)}\Bigr\|_{X_n^*}^2 \le K^2\sum_n\E_\omega\Bigl\|\sum_jd_j^{(n)}\Bigr\|_{X_n^*}^2 =K^2\E_\omega\Bigl\|\sum_jd_j\Bigr\|_{X^*}^2 . \]
Likewise, summing \(\E_\omega\|\sum_jd_j^{(n)}\|_{X_n}^2 \le K^2\E_{\omega,\eta}\|\sum_j\eta_jd_j^{(n)}\|_{X_n}^2\) over \(n\) gives \(\beta^-_{2,X}\le K\).

\emph{The Stein property and failure of the converse inequalities.} Since \(X^*\) has \(\mathrm{UMD}^+\), Bourgain's inequality gives the Stein property on \(X^*\) \cite{BourgainStein,KLW}. For \(X\) itself, Eskenazis's Proposition~5 \cite{Eskenazis} gives the dyadic Stein inequality directly from \(\mathrm{UMD}^+\) on \(X^*\). The dyadic characterisation \cite[Theorem~3.1]{Nv} then gives the Stein property on arbitrary filtrations. By Section~\ref{sec:martingale-inequalities}, the Stein inequality on \(X\), the lower randomised martingale inequality on \(X\), and the upper randomised martingale inequality on \(X^*\) each hold at every \(1<p<\infty\). Fix such a \(p\). Restricting the first two inequalities to the isometric summands \(X_n\), and the third to \(X_n^*\), gives the asserted uniform bounds for the dyadic \(L^p\) Stein constants, \(\beta^-_{p,X_n}\), and \(\beta^+_{p,X_n^*}\).

The branch in Proposition~\ref{branch} gives the required lower bound for the Paley--Walsh upper randomisation constant at \(p\). For the upper bound, the deterministic estimate in the same proposition applies to each choice of signs. Taking its \(p\)-th power and averaging over the signs gives the randomised estimate with the same constant. For each fixed \(p\) the lower bounds tend to infinity with \(n\). The isometric inclusions \(X_n\hookrightarrow X\) therefore give \(\beta^+_{p,X}=+\infty\).

For the growth estimate on the dual we put \(p'=p/(p-1)\). For a finite-dimensional space \(E\) the operator \(T_\epsilon=\sum_j\epsilon_jD_j\) on \(L^{p'}(\Omega;E)\) has transpose \(T_\epsilon\) on \(L^p(\Omega;E^*)\), by the conditional expectation identity used in \eqref{dual:pair}. Since
\[ \|T_\epsilon f\|_{p'} \le \beta_{p',E}\|E_mf-E_0f\|_{p'} \le 2\beta_{p',E}\|f\|_{p'}, \]
applying the transpose to a sum of martingale differences gives \(\beta_{p,E^*}\le2\beta_{p',E}\). Interchanging \(E\) and \(E^*\) and using \(E^{**}=E\) gives the reverse estimate with the same factor two. Thus
\[ \beta_{p,X_n^*}\asymp\beta_{p',X_n}\asymp_{p'}\sqrt{\log(n+2)} . \]
The lower bound already holds on the coordinate filtration, since the same transposition argument applies there and the randomised norm of the branch martingale is bounded by the largest of its deterministic transform norms. Hence \(X^*\) fails UMD. As it has \(\mathrm{UMD}^+\), it must fail \(\mathrm{UMD}^-\) by the two-sided characterisation in Section~\ref{sec:martingale-inequalities}.

\end{proof}

\subsection{Pisier's contraction property}

By \eqref{eq:alpha-exponents} it suffices to prove \eqref{intro:alpha} at \(p=2\). For \(|a_{ij}|\le1\) and a function \(F\) on \(\Omega_{r,s}\) with values in a Banach space we put
\[ T_a F=\sum_{i=1}^h\sum_{j=1}^l a_{ij}r_i s_j\,\E_{r,s}(r_i s_j F). \]
Since \(\E(r_i s_j r_k s_{j'})=\E(r_i r_k)\E(s_j s_{j'}) =\one_{\{i=k\}}\one_{\{j=j'\}}\), the functions \(r_i s_j\) form an orthonormal system. In particular for every Hilbert space \(H\),
\[ \|T_a F\|_{L^2(H)}^2 =\sum_{i,j}|a_{ij}|^2\|\E(r_i s_j F)\|_H^2\le\E\|F\|_H^2 . \]
To apply Lemma~\ref{lem:power} with \(q=2\) we need a fourth moment estimate for this system. For complex numbers \(b_i\) we have
\[ \E_r\Big|\sum_i r_i b_i\Big|^4\le 3\Big(\sum_i|b_i|^2\Big)^2 \]
by the three pairings of four positions. For \(z_i=\sum_j c_{ij}s_j\) we may first apply this estimate with \(s\) fixed and then use the triangle inequality in \(L^2_s\) to obtain
\[ \Big\|\sum_{i,j}c_{ij}r_i s_j\Big\|_4^2 \le\sqrt3\,\Big\|\sum_i|z_i|^2\Big\|_{L^2_s} \le\sqrt3\sum_i\|z_i\|_{L^4_s}^2 \le 3\sum_{i,j}|c_{ij}|^2 . \]

We fix \(1\le t\le\sqrt N\) and put \(D=\sqrt N/t\). For a function \(G\in L^2(\Omega_{r,s};E_n(t)^*)\) we define
\[ g_{ij}=a_{ij}\E_{r,s}(r_i s_j G). \]
Since \(|a_{ij}|\le1\), Bessel's inequality at each leaf and in the Hilbert space \(H_n^*\), respectively, gives
\begin{align*}
  \max_v\sum_{i,j}|g_{ij}(v)|^2 &\le\max_v\E_{r,s}|G(v)|^2 \le t^2\|G\|_{L^2(E_n(t)^*)}^2,\\
  \sum_{i,j}\|g_{ij}\|_{H_n^*}^2 &\le \E_{r,s}\|G\|_{H_n^*}^2 \le \|G\|_{L^2(E_n(t)^*)}^2 .
\end{align*}
Thus Lemma~\ref{lem:power}, with \(q=2\) and the system \((r_i s_j)_{i,j}\), gives
\[ \Big(\E_{r,s}\|T_a G\|_\infty^2\Big)^{1/2} \lesssim t^{1/2} N^{1/4}\|G\|_{L^2(E_n(t)^*)} =tD^{1/2}\|G\|_{L^2(E_n(t)^*)}. \]
Under the bilinear pairing the transpose of \(T_a\) is given by the same formula, since
\[ \E\langle T_a F,G\rangle =\sum_{i,j}a_{ij}\langle\E(r_i s_j F),\E(r_i s_j G)\rangle =\E\langle F,T_a G\rangle . \]
Duality therefore gives
\begin{equation}\label{eq:alpha-scale} \|T_a F\|_{L^2(E_n(t))} \lesssim tD^{1/2}\|F\|_{L^2(\ell^1(L_n))}. \end{equation}

\begin{proof}[Completion of the proof of Theorem~\ref{main}]
The estimate \eqref{eq:alpha-scale} and the Hilbert space contraction bound for \(T_a\) allow us to apply Lemma~\ref{scale} with \(a=2\). We obtain a uniform bound for \(T_a\) on \(L^2(X_n)\) and, by transposition, on \(L^2(X_n^*)\). Enlarging \(K\) if necessary, we may take it to be a common bound for all these operator norms. On a double Rademacher sum the operator acts by
\[ T_a\Big(\sum_{i,j}r_i s_j x_{ij}\Big) =\sum_{i,j}a_{ij}r_i s_j x_{ij}. \]
Consequently \(\alpha_2(X_n)\) and \(\alpha_2(X_n^*)\) are uniformly bounded.

By the \(L^2\)-norm identity for an \(\ell^2\)-sum used in the preceding subsection, the squared left-hand side of \eqref{intro:alpha} at \(p=2\) on \(X\) is the sum of the squared left-hand sides on the \(X_n\). Bounding each by \(K^2\) times its squared right-hand side and summing gives \(\alpha_2(X)\le K\). The identical argument on the dual summands gives \(\alpha_2(X^*)\le K\).

Finally, \eqref{eq:alpha-exponents} applied to \(X_n\) and \(X_n^*\) gives the asserted uniform bounds for \(\alpha_p\) at every \(1<p<\infty\).
\end{proof}

\section{Consequences for Walsh and differential operators}\label{sec:spectral}

\subsection{Reduction to independent blocks of signs}

The proof of Theorem~\ref{thm:increments} rests on the following observation. We may realise a martingale, up to an arbitrarily small error, by revealing successive independent blocks of signs. In the Walsh case we shall realise these blocks by products of coordinate signs. In the Gaussian case we shall read all the blocks from the binary expansion of a single uniformly distributed random variable.

\begin{lemma}\label{lem:blocks}
For each of \eqref{intro:upper} and \eqref{intro:lower} the optimal constant is unchanged if we restrict ourselves to uniform sign cubes with the filtration which reveals one block of \(h\) signs at a time. Here the number \(m\) of blocks and their common length \(h\) are arbitrary positive integers.
\end{lemma}

\begin{proof}
Let \(d_1,\ldots,d_m\) be martingale differences in \(L^p(\Omega;E)\) and let \(\varepsilon>0\). For each \(j\) we choose a finite-valued \(\mathcal F_j\)-measurable function \(b_j\) with \(\|d_j-b_j\|_p<\varepsilon\). We put \(\mathcal A_j=\sigma(b_1,\ldots,b_j)\), with \(\mathcal A_0\) trivial. Then
\[ e_j=\E(d_j\mid\mathcal A_j),\qquad \|d_j-e_j\|_p\le 2\|d_j-b_j\|_p<2\varepsilon . \]
The estimate follows by subtracting \(b_j\) in both terms. Since \(\mathcal A_{j-1}\subseteq\mathcal F_{j-1}\), the tower property gives \(\E(e_j\mid\mathcal A_{j-1})=0\). Replacing the \(d_j\) by the \(e_j\) changes both norms in either inequality by at most \(2m\varepsilon\).

We next realise these differences on \([0,1)^m\) with Lebesgue measure. We start at the unique atom of \(\mathcal A_0\). For each atom \(A\) of \(\mathcal A_{j-1}\) of positive probability we partition \([0,1)\) into intervals of lengths \(\Prob(B)/\Prob(A)\), one for each atom \(B\) of \(\mathcal A_j\) contained in \(A\). When the current atom is \(A\), the interval containing \(u_j\) determines the next atom \(B\). Since \(u_j\) is independent of the preceding coordinates, the probability of reaching \(B\) is \(\Prob(A)\Prob(B)/\Prob(A)=\Prob(B)\) by induction. Assigning to \(g_j(u_1,\ldots,u_j)\) the value of \(e_j\) on \(B\) therefore reproduces the joint law of the \(e_j\). Moreover, \(\E(e_j\mid\mathcal A_{j-1})=0\) gives
\[ \int_0^1 g_j(u_1,\ldots,u_{j-1},u)\,\dd u=0 . \]

We now average \(g_j\) on the dyadic boxes of side \(2^{-h}\) in its \(j\) variables. The resulting function still has integral zero in its last variable, by Fubini's theorem. It depends only on the first \(h\) binary digits of each of \(u_1,\ldots,u_j\). Each string of \(h\) digits corresponds to an interval of length \(2^{-h}\). The averages therefore form a martingale difference sequence for the block filtration of the lemma. The averages converge to \(g_j\) in \(L^p\), since \(g_j\) is constant on each of finitely many rectangles and the averages converge pointwise off their boundaries. Taking \(h\to\infty\) and then \(\varepsilon\downarrow0\) proves both inequalities with their respective block constants. The reverse comparisons follow by restriction.
\end{proof}

All signs in a block are revealed together and the corresponding difference receives just one random sign. The distinction between this procedure and revealing the signs one at a time is relevant for the one-sided inequalities \cite[Section~1]{VeraarRUMD}.

\subsection{Recovering conditional expectations}

For \(1<p<\infty\) we work on either the Walsh cubes or the Gaussian line. We write \(A\) for the negative generator of the semigroup and use the notation
\[ T_t=e^{-tA},\qquad R_t=(I+tA)^{-1} =\int_0^\infty e^{-u}T_{tu}\,\dd u . \]
The integral is understood in the strong sense. We shall recover the conditional expectations from either family by the same argument. For the Walsh semigroup this is a separation of frequencies, as in the arguments of Bourgain \cite[proof of Lemma~1]{BourgainHilbert} and Hyt\"onen \cite[Section~3]{HyLPS}. For a related argument with Poisson resolvents we refer to \cite[proof of Proposition~4.4]{Nv}.

We fix \(h\ge1\) and put \(B=\{-1,1\}^h\) with uniform probability. On \(B^m\) we denote conditional expectation given the first \(j\) blocks by \(P_j\), with \(P_0 f=\E f\). In the next lemma the successive observation times are written in \emph{decreasing} order. As time decreases to zero the semigroup recovers more information about its input.

\begin{lemma}\label{lem:recover}
Let \(\Lambda\subseteq(0,\infty)\) have zero as an accumulation point and let \(S_t=T_t\) or \(S_t=R_t\). For \(f\in L^p(B^m;E)\) and \(\varepsilon>0\) there exist \(s_0>s_1>\cdots>s_m\) in \(\Lambda\) and a linear isometry
\[ J:L^p(B^m;E)\to Y \]
such that
\begin{equation}\label{eq:recover} \|S_{s_j}Jf-JP_j f\|_Y<\varepsilon \qquad(0\le j\le m). \end{equation}
In the Walsh case \(Y=L^p(\{-1,1\}^d;E)\) for a suitable \(d\). In the Ornstein--Uhlenbeck case \(Y=L^p(\mathbb R,\gamma_1;E)\).
\end{lemma}

\begin{proof}
We shall choose the blocks one at a time. The key is that a new block can be chosen to have arbitrarily little effect at all times already selected. To this end we construct independent random variables \(\xi_i\), \(i\ge1\), uniformly distributed on \(B\), with the following property. For fixed \(i_1<\cdots<i_{j-1}\) and \(g:B^j\to E\) whose average in the last variable is zero, we have
\begin{equation}\label{eq:erase} \lim_{i\to\infty} \|S_t[g(\xi_{i_1},\ldots,\xi_{i_{j-1}},\xi_i)]\|_Y=0 \qquad(t>0). \end{equation}
It suffices to check this for \(T_t\). The resolvent formula then gives the result for \(R_t\) by dominated convergence, since all the input norms equal \(\|g\|_{L^p(B^j;E)}\).

\emph{Walsh cubes.} For each \(i\) we take the \(h\) entries of \(\xi_i\) to be products of \(i\) independent signs, using disjoint sets of coordinates for all the products. We may use an infinite list of signs for convenience. Each function under consideration depends on finitely many signs, and adding unused coordinates changes neither its norm nor the action of \(T_t\). In the Walsh expansion of \(g\) every nonzero term involves a sign from the last block, since averaging over that block gives zero. After substitution the degree of every such character is at least \(i\). Thus the norm in \eqref{eq:erase} is bounded by \(e^{-ti}\) times the sum of the norms of the finitely many Walsh coefficients of \(g\).

\emph{The Gaussian line.} Let \(\Phi\) be the standard Gaussian distribution function. Under \(\gamma_1\) the variable \(\Phi(x)\) is uniform on \((0,1)\). We take \(\xi_i(x)\) to consist of the binary digits in positions \((i-1)h+1,\ldots,ih\) of \(\Phi(x)\), replacing the digits \(0,1\) by \(-1,1\), respectively. The choice at dyadic rationals is immaterial.

We denote the same blocks of digits of \(u\in(0,1)\) by \(b_i(u)\), so that \(\xi_i=b_i\circ\Phi\). We put
\[ H_i(u)=g(b_{i_1}(u),\ldots,b_{i_{j-1}}(u),b_i(u)). \]
For \(i\) larger than the preceding indices, \(H_i\) has integral zero on every dyadic interval of length \(2^{-(i-1)h}\). Indeed, on each such interval the preceding blocks are constant and \(b_i\) takes each value in \(B\) on a set of the same measure.

For fixed \(x\in\mathbb R\) and \(t>0\), the law of \(e^{-t}x+\sqrt{1-e^{-2t}}\,G\), with \(G\) standard Gaussian, is absolutely continuous with respect to \(\gamma_1\). Since \(\Phi\) maps \(\gamma_1\) to Lebesgue measure on \((0,1)\), the law of \(\Phi(e^{-t}x+\sqrt{1-e^{-2t}}\,G)\) has a density \(k_{t,x}\in L^1(0,1)\). For any dyadic step function \(q\) and all sufficiently large \(i\), the preceding cancellation and Mehler's formula give
\[ \compactmath \|T_t(H_i\circ\Phi)(x)\|_E =\Bigl\|\int_0^1 H_i(u)\big(k_{t,x}(u)-q(u)\big)\,\dd u\Bigr\|_E \le \max_{b\in B^j}\|g(b)\|_E\,\|k_{t,x}-q\|_{L^1(0,1)} . \]
Dyadic step functions are dense in \(L^1(0,1)\), so the left-hand side tends to zero. It is bounded by \(\max_{b\in B^j}\|g(b)\|_E\) for all \(x\) and \(i\). Dominated convergence now proves \eqref{eq:erase}.

\emph{The choice of the blocks and the times.} We put \(g_j=P_jf-P_{j-1}f\), viewed as a function of its first \(j\) variables, and \(\delta=\varepsilon/(m+1)\). We start with \(F_0=P_0f\) and any \(s_0\in\Lambda\). Suppose we have chosen \(i_1<\cdots<i_{j-1}\) and \(s_0>\cdots>s_{j-1}\). By \eqref{eq:erase} we can choose \(i_j\) larger than all the previous indices such that, with \(G_j=g_j(\xi_{i_1},\ldots,\xi_{i_j})\),
\[ \|S_{s_k}G_j\|_Y<\delta\qquad(0\le k<j). \]
We now put \(F_j=F_{j-1}+G_j\). Since \(S_tF_j\to F_j\) in \(Y\) as \(t\downarrow0\), we may choose \(s_j\in\Lambda\) with \(s_j<s_{j-1}\) and \(\|S_{s_j}F_j-F_j\|_Y<\delta\). For \(T_t\) this continuity follows from the finite Walsh expansion or from Mehler's formula, since the functions used on the Gaussian line are bounded step functions with finitely many discontinuities. For \(R_t\) it follows again by dominated convergence.

Finally \(Ju=u(\xi_{i_1},\ldots,\xi_{i_m})\) is an isometry by independence, and \(JP_k f=F_k\). Since \(S_t\) fixes constants, the estimate at time \(s_0\) for \(F_0\) holds with error zero. Thus, for every \(0\le k\le m\),
\[ \|S_{s_k}Jf-JP_kf\|_Y \le\|S_{s_k}F_k-F_k\|_Y+\sum_{j>k}\|S_{s_k}G_j\|_Y <(m+1)\delta . \]
In the Walsh case we retain only the finitely many signs used in the selected products. This proves \eqref{eq:recover}.
\end{proof}

\subsection{Randomised time increments}\label{sec:increments}
In \eqref{intro:increments} each interval of a time partition carries one random sign, just as each block of Haar differences does in the inequality of Geiss \cite{Geiss}. We could equally well test any finite family of disjoint time intervals. Indeed, after inserting their endpoints into a single partition, the unwanted increments can be deleted by averaging over their signs. This is the interval version of bounded randomised variation, in which one tests the values of a vector measure on finite families of disjoint measurable sets \cite[Definition~3.1]{NvWvar}. A related sharp constant appears in a bilinear estimate of Arhancet and Kriegler \cite[Theorem~1.1 and Definition~2.1]{ArhancetKriegler}. Already for the heat semigroup on \(\mathbb R\), the best constant in their estimate for the time derivative of the semigroup is the optimal martingale transform constant for complex multipliers of modulus one. In the definition of \(\beta_{p,E}\) used here the multipliers are signs.

\begin{proof}[Proof of Theorem~\ref{thm:increments}]
We prove the upper estimate for both semigroups and in every dimension. For the reverse estimate we use only times in \(\Lambda\) and, in the Gaussian case, only dimension one.

\emph{The upper estimate.} We use the finite-time form of Rota's dilation \cite{Rota}, as in the proof of \cite[Corollary~21]{HLN}. Let \(\mu\) be the uniform measure on the cube or standard Gaussian measure on \(\mathbb R^d\). In both cases the transition kernel of \(T_s\) is reversible with respect to \(\mu\). Indeed, if \(Z\) has law \(\mu\), a transition on the cube replaces each sign independently by its opposite with probability \((1-e^{-s})/2\), as is seen by testing on Walsh characters. The resulting pair has the same law in either order. In the Gaussian case the pair is \((Z,e^{-s}Z+\sqrt{1-e^{-2s}}\,Z')\), with \(Z'\) an independent copy of \(Z\). Its centred Gaussian law is symmetric since both marginal covariance matrices are \(I_d\) and the cross covariance is \(e^{-s}I_d\).

For \(0\le t_0<\cdots<t_m\) we put \(u_j=t_j/2\). Starting with \(Z_0\) of law \(\mu\), we form a Markov chain at the times \(0,u_0,\ldots,u_m\) using the preceding transitions over the successive time gaps. A zero gap leaves the state unchanged. For \(f\in L^p(\mu;E)\) we have, with \(\mathcal G_j=\sigma(Z_{u_j},\ldots,Z_{u_m})\),
\begin{equation}\label{eq:common-dilation} M_j:=\E(f(Z_0)\mid\mathcal G_j)=(T_{u_j}f)(Z_{u_j}), \qquad \E(M_j\mid Z_0)=(T_{t_j}f)(Z_0). \end{equation}
Indeed, given \(Z_{u_j}\), the later observations give no further information about \(Z_0\). Reversibility gives the first identity, and conditioning back on \(Z_0\) gives \(T_{u_j}T_{u_j}=T_{t_j}\).

In the order \(M_m,\ldots,M_0\) we have a martingale. Conditioning on \(Z_0\) for each fixed choice of signs and applying \eqref{eq:initial-value} in this order gives
\begin{align*}
  \Big(\E_r\Big\|\sum_{j=1}^m r_j(T_{t_{j-1}}-T_{t_j})f \Big\|_{L^p(\mu;E)}^p\Big)^{1/p} &\le \Big\|\sum_{j=1}^m r_j(M_{j-1}-M_j)\Big\|_{L^p}\\
  &\le \beta^+_{p,E}\|M_0\|_{L^p} \le \beta^+_{p,E}\|f\|_{L^p(\mu;E)} .
\end{align*}
The same bound holds for \(R_t\). In fact, the randomised sum for \(R_t\) is the average, with weight \(e^{-u}\,\dd u\), of the corresponding sums for \(T_t\) at the times \(ut_j\). The upper estimate for \(T_t\) holds for arbitrary partitions, so the times \(ut_j\) need not belong to \(\Lambda\). Minkowski's inequality gives the assertion.

\emph{The reverse estimate.} Let \(C\) be any finite admissible constant for \(S_t=T_t\) or \(S_t=R_t\), with the times restricted to \(\Lambda\). In the notation of Lemma~\ref{lem:recover} let \(d_1,\ldots,d_m\) be martingale differences on \(B^m\) and put \(f=\sum_jd_j\). Then \(d_j=(P_j-P_{j-1})f\). For the isometry and the times in that lemma we have
\begin{equation}\label{eq:recover-difference} \|Jd_j-(S_{s_j}-S_{s_{j-1}})Jf\|_Y<2\varepsilon . \end{equation}
The times \(s_m<\cdots<s_0\) form an admissible partition, and reversing the order of the independent signs preserves their law. The triangle inequality and the isometry of \(J\) give
\[ \Big(\E_r\Big\|\sum_jr_jd_j\Big\|_{L^p(B^m;E)}^p\Big)^{1/p} \le C\|f\|_{L^p(B^m;E)}+2m\varepsilon . \]
Letting \(\varepsilon\downarrow0\) and applying Lemma~\ref{lem:blocks} gives \(\beta^+_{p,E}\le C\). This proves all the equalities, including the case of infinite constants. The characterisation of \(\mathrm{UMD}^+\) follows by the independence of the exponent recalled in Section~\ref{sec:martingale-inequalities}.
\end{proof}

\begin{remark}
The argument on the Gaussian line applies more generally to a strongly continuous reversible Markov semigroup on a probability space \((S,\mu)\) carrying a uniform random variable on \((0,1)\). In fact, if \(U\) is such a variable, we only need the law of \(U\) under the transition probability at time \(t\) from \(x\) to be absolutely continuous with respect to Lebesgue measure for each \(t>0\) and almost every \(x\). This holds, in particular, if the transition probabilities are absolutely continuous with respect to \(\mu\). The proof of Lemma~\ref{lem:recover} then applies with \(U\) in place of \(\Phi\) and with \(k_{t,x}\) the density of this law. For the upper estimate, reversibility gives \eqref{eq:common-dilation} for the finite chain formed with these transition probabilities. Thus the optimal increment constant is again \(\beta^+_{p,E}\), for the semigroup and its resolvents, even with times restricted to \(\Lambda\).
\end{remark}

\begin{remark}[Semi-\(R\)-boundedness]
We use second moments over the auxiliary signs throughout this remark. For successive increments \(D_j=T_{t_{j-1}}-T_{t_j}\) of a single partition, the Rademacher contraction principle puts the second-moment version of \eqref{intro:increments} in the equivalent form
\[ \Big(\E_r\Big\|\sum_{j=1}^m r_j a_j D_j f\Big\|_Y^2\Big)^{1/2} \le C\|a\|_{\ell_m^\infty}\|f\|_Y \qquad(a_1,\ldots,a_m\in\mathbb R). \]
Here \(Y\) is the relevant \(E\)-valued \(L^p\)-space. Taking all \(a_j=1\) recovers that version of \eqref{intro:increments}. Semi-\(R\)-boundedness of the family of all increments means that
\[ \Big(\E_r\Big\|\sum_{j=1}^m r_j a_j(T_{s_j}-T_{u_j})f \Big\|_Y^2\Big)^{1/2} \le M\|a\|_{\ell_m^2}\|f\|_Y \]
for arbitrary intervals \((s_j,u_j]\subseteq[0,\infty)\), including repetitions, and arbitrary scalars \(a_j\) \cite[Definition~1.2]{VeraarWeis}. With all coefficients equal to one, the two coefficient norms are \(1\) and \(\sqrt m\), respectively.

On \(X\) the latter estimate holds uniformly in the dimension for both semigroups. Indeed, \eqref{eq:common-dilation} represents all the \(T_{t_j}\) by conditional expectations along a common reverse filtration, followed by conditioning on \(Z_0\). We may order any finite list of times, using the same conditional expectation for repeated times. For arbitrary \(f_j\in Y\) and fixed signs,
\[ \Big\|\sum_j r_j T_{t_j}f_j\Big\|_Y \le\Big\|\sum_j r_j \E(f_j(Z_0)\mid\mathcal G_j)\Big\|_{L^p}. \]
Taking second moments in the signs, we obtain an \(R\)-bound \(M_0\) for the semigroup from the Stein property of \(X\), independently of the dimension. The increments therefore have \(R\)-bound at most \(2M_0\). Taking \(f_j=a_j f\) gives the semi-\(R\)-bound since \(\E_r|\sum_jr_ja_j|^2=\sum_j|a_j|^2\). By Theorem~\ref{thm:increments} the estimate with \(\ell_m^\infty\) for successive increments fails on \(X\), even for the Ornstein--Uhlenbeck semigroup on the Gaussian line.
\end{remark}

\subsection{Resolvents and functional calculi}
Fix \(1<p<\infty\). We consider the Walsh number operators \(W_d\) on the uniform sign cubes, the Ornstein--Uhlenbeck operators \(A_d\) on standard Gaussian space, and the operators \(L_d=-\Delta\) and \(P_d=L_d^{1/2}\) on Euclidean space with Lebesgue measure. In each case the underlying space is the corresponding \(L^p\)-space of functions with values in \(E\). For a family \((B_d)_{d\ge1}\), an \(R\)-sectorial bound of angle less than \(\pi/2\) is dimension-free if there is a common sector \(\overline{\Sigma_\theta}\), with \(0<\theta<\pi/2\), containing all the spectra and
\[ \sup_{d\ge1}\mathcal R\{\lambda(\lambda-B_d)^{-1}: \lambda\notin\overline{\Sigma_\theta}\}<\infty, \qquad \Sigma_\theta=\{z\ne0:|\arg z|<\theta\}. \]
Thus the operators in each individual random sum act in a fixed dimension.

\begin{corollary}\label{spectral:cor}
For \(E=X\) and for \(E=X^*\), each of the four families is dimension-free \(R\)-sectorial of angle less than \(\pi/2\). None admits a dimension-free bounded \(H^\infty\)-calculus on any sector of angle less than \(\pi\). For the Ornstein--Uhlenbeck, Laplace and Poisson operators the calculus fails already in dimension one.
\end{corollary}
\begin{proof}
Both \(X\) and \(X^*\) have the Stein property by Theorem~\ref{main}. For each of the four families this is equivalent to the asserted resolvent bound \cite[Theorem~4.1]{Nv}. Neither space is UMD. For \(L_1\), a bounded calculus gives bounded imaginary powers and hence UMD by Guerre-Delabri\`ere's theorem \cite[Corollary~10.5.2]{HNVW2}. The same conclusion follows for \(P_1\) from \(L_1^{is}=P_1^{2is}\).

For the Walsh and Ornstein--Uhlenbeck operators we can use \eqref{eq:recover-difference} with deterministic signs. Indeed, suppose that the \(W_d\) have a common calculus bound \(C\) on \(\Sigma_\theta\), \(0<\theta<\pi\), or that \(A_1\) has such a bound. For \(s_0>\cdots>s_m>0\) and signs \(\epsilon_j\) we consider the rational function
\[ H(z)=\sum_{j=1}^m\epsilon_j \Big(\frac1{1+s_jz}-\frac1{1+s_{j-1}z}\Big). \]
It is \(O(|z|)\) at zero and \(O(1/|z|)\) at infinity, so it is an admissible test function for the calculus. For \(z\in\Sigma_\theta\) the identity
\[ |1+sz|^2=(1+s|z|)^2-4s|z|\sin^2(\tfrac12\arg z) \]
gives \(|1+sz|\ge\cos(\theta/2)(1+s|z|)\). Consequently
\[ |H(z)|\le\int_{s_m}^{s_0}\frac{|z|}{|1+sz|^2}\,\dd s \le\frac1{\cos^2(\theta/2)} \int_0^\infty\frac{|z|}{(1+s|z|)^2}\,\dd s =\frac1{\cos^2(\theta/2)} . \]
The first inequality follows by integrating the derivative of \(s\mapsto(1+sz)^{-1}\) on the successive intervals. The calculus would therefore bound every signed sum of the corresponding resolvent differences by \(C/\cos^2(\theta/2)\) in operator norm. For an arbitrary martingale difference sequence on \(B^m\), \eqref{eq:recover-difference} with \(S_t=R_t\) now gives
\[ \Big\|\sum_j\epsilon_jd_j\Big\|_p \le \frac{C}{\cos^2(\theta/2)} \Big\|\sum_jd_j\Big\|_p+2m\varepsilon . \]
Letting \(\varepsilon\downarrow0\) yields the UMD inequality, since the proof of Lemma~\ref{lem:blocks} applies without change to fixed signs. This contradicts Theorem~\ref{main}.
\end{proof}

For the Poisson generator on \(L^p(\mathbb R^d;E)\), Kalton, Lorist and Weis \cite[discussion after Theorem~2.4.9]{KLW} asked the analogue of Problem~P.7 in \cite{HNVW2}. Corollary~\ref{spectral:cor} gives a negative answer already for \(d=1\). As for the Laplacian, the spaces \(E\) for which the one-dimensional Poisson generator is \(R\)-sectorial are precisely those with the Stein property \cite[Theorem~4.1 and Corollary~4.5]{Nv}. With circle randomisation, the \(R\)-bound of \(\{(I+tB)^{-1}:t>0\}\) for either \(B=L_1\) or \(B=P_1\) even equals the optimal Stein constant at the same exponent \(p\) and with the same randomisation \cite[Corollary~4.5]{Nv}.

For comparison, if \(E\) is UMD, each family has a dimension-free bounded calculus at an angle below \(\pi/2\). To see the uniformity, take the direct sum over \(d\) of its positive contraction semigroups on the disjoint union of the underlying measure spaces. On the \(E\)-valued \(L^p\)-space the Hieber--Pr\"uss theorem gives the direct sum generator a bounded calculus at angles above \(\pi/2\) \cite[Theorem~10.7.12]{HNVW2}. Its \(R\)-sectorial angle is below \(\pi/2\) by \cite[Theorem~4.1]{Nv}, since in the \(p\)-th sign moment the componentwise resolvent estimates sum over \(d\). The Kalton--Weis angle comparison then gives a calculus at an angle below \(\pi/2\), whose bound passes to each component \cite[Section~8]{NvOU}.

Finally, the upper martingale inequality on \(X^*\) gives an estimate on \(X\) itself. Equip \(\Omega_d=\{-1,1\}^d\) with uniform measure and put \(Y=L^p(\Omega_d;X)\) and \(p'=p/(p-1)\). For \(f_1,\ldots,f_d\in Y\), the generalised Pisier inequality of Hyt\"onen and Naor \cite[Theorem~1.4 and Corollary~1.5]{HN} gives
\[ \Big\|\sum_{j=1}^d W_d^{-1}\partial_j f_j\Big\|_Y \le \beta^+_{p',X^*} \Big(\E_r\Big\|\sum_{j=1}^d r_j f_j\Big\|_Y^p\Big)^{1/p}. \]
Here \(\partial_j w_A=\one_{\{j\in A\}}w_A\), and \(W_d^{-1}\) is zero on constants and divides by \(|A|\) on every other character. By \eqref{eq:initial-value} at exponent \(p'\), the convention of \cite{HN} allowing a nonzero initial martingale value gives the same optimal constant. Substituting \(\partial_j f_j\) for \(f_j\) leaves the left side unchanged, since \(\partial_j^2=\partial_j\), and gives the form proved under Stein and \(\mathrm{UMD}^-\) in \cite[Corollary~2 and Remark~3]{Eskenazis}.

\appendix
\section{Estimates for the Stein projection}
The proof of Theorem~\ref{main} obtains the Stein property by duality. Here we give the more precise estimate for the projection on \(E_n(t)\) at each individual scale and a direct estimate when the coefficient measures satisfy a common weighted quadratic bound.

\subsection{The estimate at a single scale}\label{sec:insert}

Let \(E_k\), \(0\le k\le L\), be the conditional expectations of an arbitrary finite filtration on \(\Omega\), and let \(k_1,\ldots,k_d\in\{0,\ldots,L\}\), with repetitions allowed. We take two independent families \(\eta,\zeta\) of independent signs or Steinhaus variables, independent also of \(\Omega\). The Stein projection acts by
\[ \Pj F(\omega,\zeta)=\sum_{j=1}^d\zeta_j E_{k_j}\widehat F_j(\omega), \qquad \widehat F_j=\E_\eta(\overline{\eta_j}F). \]
On identifying the two auxiliary probability spaces, we have \(\Pj^2=\Pj\), since the coefficient of \(\zeta_j\) in \(\Pj F\) is \(E_{k_j}\widehat F_j\). For \(F=\sum_j\eta_j f_j\) we recover the sum in the Stein inequality. The input in Appendix~\ref{sec:maj} depends nonlinearly on the auxiliary variables, so here we consider general \(F\).

\begin{corollary}\label{endpoint}
With \(1\le t\le\sqrt N\) and \(D=\sqrt N/t\) we have
\begin{equation}\label{endpoint-est} \|\Pj F\|_{L^2(E_n(t))} \lesssim tD^{2/3}\sqrt{\log(eD)}\,\|F\|_{L^2(\ell^1(L_n))}. \end{equation}
For an arbitrary family of complex leaf measures \(f_j\) we also have
\begin{equation}\label{eq:stein-density} \Big\|\sum_j\zeta_j E_{k_j} f_j\Big\|_{L^2(E_n(t))} \lesssim tD^{2/3} \Big\|\sum_{v\in L_n}\Big(\sum_j|f_j(v)|^2\Big)^{1/2}\Big\|_{L^2_\omega}. \end{equation}
\end{corollary}

\begin{proof}
For \(G\in L^2_{\omega,\zeta}(E_n(t)^*)\) we put \(g_j=\E_\zeta(\zeta_j G)\) and \(h_j=E_{k_j}g_j\). We claim that
\begin{equation}\label{eq:insert-square} \Big(\E_\omega\max_v\sum_j|h_j(v)|^2\Big)^{1/2} \lesssim tD^{2/3}\|G\|_{L^2(E_n(t)^*)}. \end{equation}
For this purpose we enlarge the filtration by revealing each \(\zeta_j\) immediately after time \(k_j\), in order of increasing \(j\) in the event of a tie. More precisely, once we have revealed \(\mathcal F_k\), we adjoin one at a time the variables with \(k_j=k\) before proceeding to \(\mathcal F_{k+1}\). At the final time we adjoin the remaining variables in the same way. If \(\Delta_j G\) is the difference of the conditional means of \(G\) just after and just before we reveal \(\zeta_j\), then
\[ \E_\zeta(\zeta_j\Delta_j G)=E_{k_j}\E_\zeta(\zeta_j G)=h_j . \]
Indeed, the earlier mean is independent of \(\zeta_j\). In the later mean the factor \(\zeta_j\) can be taken inside the conditional expectation. Averaging over all the auxiliary variables then leaves only the conditional expectation in \(\mathcal F_{k_j}\). By the Cauchy--Schwarz inequality,
\[ \max_v\sum_j|h_j(v)|^2 \le \E_\zeta\max_v\sum_j|\Delta_jG(v)|^2 . \]
Adding the squares of the remaining differences and applying Proposition~\ref{prop:leaf-square} to the enlarged filtration proves \eqref{eq:insert-square}.

For arbitrary \(f_j\), the integral pairing gives
\[ \E_{\omega,\zeta}\Big\langle\sum_j\zeta_jE_{k_j}f_j,G\Big\rangle =\E_\omega\sum_j\langle f_j,h_j\rangle . \]
At each leaf we use the Cauchy--Schwarz inequality in \(j\) and then sum over the leaves. The resulting bound is
\[ \E_\omega\bigg[ \sum_v\Big(\sum_j|f_j(v)|^2\Big)^{1/2} \max_w\Big(\sum_j|h_j(w)|^2\Big)^{1/2}\bigg] . \]
Another application of the Cauchy--Schwarz inequality, now in \(\omega\), and \eqref{eq:insert-square} prove \eqref{eq:stein-density} by duality.

For \(f_j=\widehat F_j\) the same pairing equals \(\E_{\omega,\eta}\langle F,\sum_j\overline{\eta_j}h_j\rangle\). In addition to \eqref{eq:insert-square} we have
\[ \sum_j\E_\omega\|h_j\|_{H_n^*}^2 \le\sum_j\E_\omega\|g_j\|_{H_n^*}^2 \le\E_{\omega,\zeta}\|G\|_{H_n^*}^2 \]
by contractivity and Bessel's inequality. These are precisely the two bounds used in the proof of Theorem~\ref{syn:endpoint}. Applying Lemma~\ref{lem:power} to \(h_j\) with \(q=\max\{2,\lceil\log D\rceil\}\) as in that proof gives
\[ \Big(\E_{\omega,\eta}\Big\|\sum_j\overline{\eta_j}h_j \Big\|_\infty^2\Big)^{1/2} \lesssim tD^{2/3}\sqrt{\log(eD)}\,\|G\|_{L^2(E_n(t)^*)}. \]
This proves \eqref{endpoint-est} by duality.
\end{proof}

Finally, by orthogonality and Bessel's inequality,
\begin{equation}\label{eq:stein-hilbert} \|\Pj F\|_{L^2(H_n)}^2 =\sum_j\|E_{k_j}\widehat F_j\|_{L^2(H_n)}^2 \le\sum_j\|\widehat F_j\|_{L^2(H_n)}^2\le\|F\|_{L^2(H_n)}^2 . \end{equation}
Together with \eqref{endpoint-est} and Lemma~\ref{scale} this gives a uniform bound for \(\Pj\) on \(L^2(X_n)\), since \(\sqrt{\log(eD)}\lesssim D^{1/12}\).

\subsection{A weighted estimate for conditional expectations}

For a probability \(p\) on the leaves we write \(W_p(x)=\sum_v |x_v|^2/p(v)\), with \(0/0=0\) and a positive numerator over zero interpreted as \(+\infty\). Pointwise in \(\omega\) the Cauchy--Schwarz inequality gives
\[ \sum_v\Big(\sum_j|f_j(v)|^2\Big)^{1/2} \le \Big(\sum_j W_p(f_j)\Big)^{1/2}. \]
Equality is attained by taking \(p(v)\) proportional to \((\sum_j|f_j(v)|^2)^{1/2}\), with an arbitrary choice if all the \(f_j\) vanish. Thus \eqref{eq:stein-density} gives a weighted bound of order \(tD^{2/3}\) even when we only assume that \(\sum_j W_p(f_j)\) is integrable. For completeness we also give the following estimate with explicit constants for bounded \(\sum_j W_p(f_j)\).

\begin{proposition}
Let \(E_k=\E(\cdot\mid\mathcal F_k)\), \(0\le k\le L\), for a filtration on a finite probability space \(\Omega\). Let \(f_1,\ldots,f_d\) be random complex measures on \(L_n\), and suppose that a random probability \(p\) on \(L_n\) satisfies \(\sum_{j=1}^d W_p(f_j)\le B^2\) pointwise on \(\Omega\). Put \(N=n+1\). For any \(k_1,\ldots,k_d\in\{0,\ldots,L\}\), \(R>0\), integer \(M\ge1\), and \(1\le t\le\sqrt N\), one has
\[ \Big\|\sum_j\zeta_j E_{k_j}f_j\Big\|_{L^2(E_n(t))} \le B\Bigl(t\sqrt M+(\sqrt{2n}\,R)^{1/2} +\frac{N}{R\sqrt M}\Bigr). \]
Here the \(\zeta_j\) are independent signs or circle variables on a probability space \(\Omega_\zeta\) independent of \(\Omega\), and the norm on the left is taken over \(\Omega\times\Omega_\zeta\).
\end{proposition}

\begin{proof}
For a probability \(\mu\) and a function \(g\) on the leaves we put
\[ b_\mu(g)=\Big(\sum_v\mu(v)|g(v)|^2\Big)^{1/2}. \]
We first show that for any two probabilities \(\mu,\nu\),
\begin{equation}\label{eq:move-dual} b_\mu(g)\le b_\nu(g) +\big(\sqrt{2n}\,\|\mu-\nu\|_{H_n}\big)^{1/2}\|g\|_{H_n^*}. \end{equation}
We use the elementary coupling for the tree distance \cite{EvansMatsen,MatheyValette}. There exist random leaves \(V,W\) with laws \(\mu,\nu\) such that at every node \(I\)
\[ \Prob(\one_I(V)\ne\one_I(W))=|\mu(I)-\nu(I)|. \]
Indeed, at every leaf we pair the common part of the two masses. Proceeding upwards, at each node we pair as much of the remaining mass of one measure in either child as possible with remaining mass of the other measure in its sibling. After this operation only one measure can have unpaired mass in the node, and this mass equals \(|\mu(I)-\nu(I)|\). All of it must eventually be paired with mass outside the node, since no mass remains at the root. This gives the asserted joint law.

For a minimising extension \(u\) of \(g\) we write \(c_I=u_I-u_{I^-}\). In the difference \(g(V)-g(W)=\sum_I c_I(\one_I(V)-\one_I(W))\) only the nodes separating the two leaves occur. Denoting their set by \(\mathcal C\) and writing \(a_I=|\mu(I)-\nu(I)|\), we have almost surely
\[ |g(V)-g(W)|^2 \le\Big(\sum_{I\in\mathcal C}a_I\Big) \Big(\sum_{I\in\mathcal C}\frac{|c_I|^2}{a_I}\Big). \]
Nodes with \(a_I=0\) occur with probability zero. The first factor is at most \(\sqrt{2n}\|\mu-\nu\|_{H_n}\), since at most two nodes at each positive depth separate the leaves. The expectation of the second is at most \(\sum_I|c_I|^2=\|g\|_{H_n^*}^2\). The triangle inequality in \(L^2\) now gives \eqref{eq:move-dual}.

We return to the notation \(g_j,h_j\) of the proof of Corollary~\ref{endpoint} and assume \(\|G\|_{L^2(E_n(t)^*)}\le1\). We set \(p_k=E_kp\) and define \(q_k\) and \(A_k\) from \(p_k\) as in Proposition~\ref{prop:leaf-square}. The proof of \eqref{eq:changes}, with weight one, gives
\[ R^2\E\sum_{k=1}^L\one_{A_k}\le\E U_L-\E U_0\le N, \]
since \(U_0=\|p_0\|_{H_n}^2\ge0\). We number the successive values of the reference probability by \(J_k=1+\sum_{i=1}^k\one_{A_i}\), and denote its \(a\)-th value by \(Q_a\), assigning it any fixed probability if that value is never reached. In particular \(q_k=Q_a\) on \(\{J_k=a\}\) and \(\Prob(J_L>M)\le N/(MR^2)\).

Put \(B_j=\{J_{k_j}\le M\}\). For each \(a\le M\), conditional Jensen's inequality gives
\[ \sum_j\E\big[\one_{\{J_{k_j}=a\}}b_{Q_a}(h_j)^2\big] \le\sum_j\E\big[\one_{\{J_{k_j}=a\}}b_{Q_a}(g_j)^2\big] \le\E\max_v\sum_j|g_j(v)|^2\le t^2 . \]
For the first inequality we used that \(\one_{\{J_{k_j}=a\}}Q_a=\one_{\{J_{k_j}=a\}}q_{k_j}\) is \(\mathcal F_{k_j}\)-measurable. The last inequality follows by Bessel's inequality at each leaf and \eqref{eq:dual-sum}. Summing over \(a\le M\) and using \eqref{eq:move-dual} with \(\|p_{k_j}-q_{k_j}\|_{H_n}\le R\), we obtain
\[ \Big(\sum_j\E\one_{B_j}b_{p_{k_j}}(h_j)^2\Big)^{1/2} \le t\sqrt M+(\sqrt{2n}\,R)^{1/2}, \]
where we used \(\sum_j\E\|h_j\|_{H_n^*}^2\le1\).

The pairing to be estimated is \(\sum_j\E\langle f_j,h_j\rangle\). On \(B_j\) we apply the Cauchy--Schwarz inequality with weight \(p\), using \(\sum_jW_p(f_j)\le B^2\) and \(\E\one_{B_j}b_p(h_j)^2=\E\one_{B_j}b_{p_{k_j}}(h_j)^2\). The resulting bound is \(B(t\sqrt M+(\sqrt{2n}\,R)^{1/2})\). On \(B_j^c\) we instead use Hilbert space duality. Since \(\|f_j\|_{H_n}^2\le N\|f_j\|_1^2\le NW_p(f_j)\), the remaining part of the pairing is bounded in modulus by
\[ \Big(\sum_j\E\one_{B_j^c}\|f_j\|_{H_n}^2\Big)^{1/2} \Big(\sum_j\E\|h_j\|_{H_n^*}^2\Big)^{1/2} \le B\sqrt{N\Prob(J_L>M)}\le\frac{NB}{R\sqrt M}. \]
Taking the supremum over \(G\) proves the proposition.
\end{proof}

\section{A lower bound for the Stein projection using the majority function}\label{sec:maj}
We consider the Stein projection \(\Pj\) of Appendix~\ref{sec:insert} at scale \(t=1\). For a function \(F(s,\eta)\) taking values in the measures on \(L_n\), where \(s\) denotes the coordinates of the filtered sign cube and \(\eta\) the independent auxiliary variables, write
\[ A(F)=\big(\E_{s,\eta}\|F\|_{H_n}^2\big)^{1/2},\qquad B(F)=\big(\E_{s,\eta}\|F\|_1^2\big)^{1/2}. \]
By \eqref{eq:stein-hilbert}, \(\|\Pj F\|_{L^2(H_n)}\le A(F)\). Since \(\|x\|_{E_n(1)}\le\|x\|_{H_n}\), this proves \eqref{gain} below for \(\gamma=0\). How far can one increase \(\gamma\in[0,1]\) while keeping the estimate uniform in \(n\)?
\begin{equation}\label{gain} \|\Pj F\|_{L^2(E_n(1))} \lesssim_\gamma A(F)^{1-\gamma}B(F)^\gamma . \end{equation}
We take \(F(s,\eta)\) to be a unit point mass. The first coordinate of its leaf is the value of the majority function on \(m\) signs. The remaining coordinates are obtained by repeating each of \(s_1,\ldots,s_m\) in a block of length \(h\). Varying \(m\) and \(h\) gives the following bound.

\begin{theorem}
For each odd \(m\ge1\) and integer \(h\ge1\), put \(n=1+mh\). Equip the uniform sign cube \(\{-1,1\}^m\) with its coordinate filtration \(\mathcal F_j=\sigma(s_1,\ldots,s_j)\), with \(\mathcal F_0\) trivial. In the Stein projection \(\Pj\) of Appendix~\ref{sec:insert}, take \(k_j=j-1\) for \(1\le j\le m\). There is a random leaf \(\sigma(s,\eta)\in L_n\) such that the function \(F(s,\eta)=e_{\sigma(s,\eta)}\) satisfies
\[ B(F)=1,\qquad A(F)=\sqrt{n+1},\qquad \|\Pj F\|_{L^2(E_n(1))}\asymp\min\{\sqrt m,\sqrt h\}. \]
The constants are absolute in both randomisation conventions. In particular, taking \(h=m\) gives \(\|\Pj F\|_{L^2(E_n(1))}\asymp n^{1/4}\), and \eqref{gain} fails for every \(\gamma>1/2\).
\end{theorem}

\begin{proof}
\emph{The choice of the leaf.} Write \(E_j\) for conditional expectation given \(\mathcal F_j\). Since \(k_j=j-1\), the \(j\)-th coefficient is averaged just before \(s_j\) is revealed. Writing \(a^h\) for a string of \(h\) copies of the sign \(a\), put
\[ u(s)=(+,s_1^h,\ldots,s_m^h),\qquad v(s)=(-,s_1^h,\ldots,s_m^h),\qquad g(s)=e_{u(s)}-e_{v(s)}. \]
The two leaves have identical blocks after their first sign. To choose between them, put \(r_i=\eta_i\) for sign randomisation and \(r_i=\operatorname{sgn}(\Re\eta_i)\) for circle randomisation, with an arbitrary value at zero. In either case the \(r_i\) are independent uniform signs. Since \(m\) is odd, \(\sum_i s_i r_i\ne0\). Choose \(\sigma(s,\eta)=u(s)\) if this sum is positive and \(\sigma(s,\eta)=v(s)\) otherwise. Then
\[ F(s,\eta)=e_{v(s)} +\one_{\{\sum_{i=1}^m s_ir_i>0\}}g(s). \]
A unit point mass has total variation one, and its squared tree norm counts the \(n+1\) nodes on its path from the root to the leaf. Consequently \(B(F)=1\) and \(A(F)=\sqrt{n+1}\).

\emph{The first coefficient of the majority function.} For either choice of the auxiliary variables, \(\E(\overline{\eta_j}\mid r_j)=\kappa r_j\). For signs \(\kappa=1\). For circle variables the conditional law given \(r_j=1\) is uniform on the right semicircle, so the imaginary part has mean zero and the mean of the real part is \(\pi^{-1}\int_{-\pi/2}^{\pi/2}\cos\theta\,\dd \theta=2/\pi\). The opposite semicircle gives the opposite mean. Thus \(\kappa=2/\pi\) in this case. Independence allows us to condition on all the \(r_i\) in the same identity.

Fix \(s\) and the signs \(r_i\) for \(i\ne j\), and write \(b=\sum_{i\ne j}s_ir_i\). If this even integer is nonzero, then \(|b|\ge2\), so \(b+s_jr_j\) has the sign of \(b\) for both values of \(r_j\). Hence \(\one_{\{b+s_jr_j>0\}}\) is constant in \(r_j\) and its product with \(r_j\) has mean zero. If \(b=0\), the indicator equals one precisely when \(r_j=s_j\). Hence
\[ \E_{r_j}\big[r_j\one_{\{b+s_jr_j>0\}}\big] =\tfrac12s_j\one_{\{b=0\}}. \]
For \(m=2k+1\) the event \(\{b=0\}\) has probability \(c_m=4^{-k}\binom{2k}{k}\), since exactly \(k\) of the \(2k\) products \(s_i r_i\) with \(i\ne j\) must be positive. The term \(e_{v(s)}\) in \(F\) is independent of \(\eta\), and \(\E\overline{\eta_j}=0\). Thus, with \(\alpha_m=\kappa c_m/2\), the \(j\)-th coefficient of \(F\) and its Stein projection are given by
\[ \widehat F_j(s)=\alpha_m s_j g(s),\qquad Y(s,\zeta):=(\Pj F)(s,\zeta) =\alpha_m\sum_{j=1}^m\zeta_j E_{j-1}(s_jg)(s). \]
Stirling's formula gives \(c_m\asymp m^{-1/2}\) for \(k\ge1\), and \(c_1=1\). Thus \(\alpha_m\asymp m^{-1/2}\) for both choices of the auxiliary variables.

\emph{The two upper bounds.} Since \(\|g(s)\|_1=2\), each conditional mean \(E_{j-1}(s_jg)\) has total variation at most two. It follows pointwise that \(\|Y\|_1\le2m\alpha_m\lesssim\sqrt m\). For the Hilbert bound, fix a prefix of length \(j-1\) and denote by \(g_+\) and \(g_-\) the two values of \(E_jg\) on its children. Then \(E_{j-1}g=(g_++g_-)/2\) and \(E_{j-1}(s_jg)=(g_+-g_-)/2\). Consequently
\[ (E_j-E_{j-1})g=s_j E_{j-1}(s_jg). \]
Multiplication by \(s_j\) preserves the norm. Orthogonality of the \(\zeta_j\) first, and then of the martingale differences \((E_j-E_{j-1})g\) in \(L^2_s(H_n)\), gives
\[ \E_{s,\zeta}\|Y\|_{H_n}^2 =\alpha_m^2\sum_{j=1}^m\E_s\|(E_j-E_{j-1})g\|_{H_n}^2 =\alpha_m^2\big(\E_s\|g\|_{H_n}^2-\|E_0g\|_{H_n}^2\big) \le 2n\alpha_m^2 . \]
Indeed, \(g=e_{u(s)}-e_{v(s)}\) has mass zero at the root and masses \(1,-1\) at two distinct nodes at every positive depth. Since \(n/m=h+1/m\le2h\), the Hilbert bound is \(\lesssim\sqrt h\). The sum norm \(E_n(1)\) is dominated by each of the two norms, which gives the claimed upper estimate.

\emph{The mass on leaves with a prescribed first differing block.} Fix \(s\in\{-1,1\}^m\). The measure \(Y(s,\zeta)\) is supported on leaves of the form \(u(t)\) or \(v(t)\), with \(t\in\{-1,1\}^m\), since all the conditional means defining \(Y\) are averages of measures with this support. Among the leaves \(u(t)\) group together those whose first differing sign from \(s\) occurs in block \(i\). This gives the disjoint sets
\[ S_i=\{u(t):t_1=s_1,\ldots,t_{i-1}=s_{i-1},\ t_i=-s_i\}, \qquad 1\le i\le m . \]
For any set \(S\) of leaves write \(m_S(x)=\sum_{v\in S}x(v)\). To compute the \(\zeta_i\)-coefficient of \(m_{S_i}(Y)\), let \(t\) be uniform on \(\{-1,1\}^m\) and condition on \(t_1=s_1,\ldots,t_{i-1}=s_{i-1}\). Then \(m_{S_i}(g(t))\) is one when \(t_i=-s_i\) and zero otherwise. The remaining signs do not affect this mass. Hence
\[ m_{S_i}\big(E_{i-1}(s_i g)(s)\big) =\E_t\big[t_i\one_{\{t_i=-s_i\}}\mid t_1=s_1,\ldots,t_{i-1}=s_{i-1}\big] =-s_i/2 . \]
Multiplying by \(\overline{\zeta_i}\) and averaging extracts this one term from the expansion of \(m_{S_i}(Y)\). Since \(|\zeta_i|=1\), we obtain, for every fixed \(s\),
\[ \E_\zeta|m_{S_i}(Y)| \ge\big|\E_\zeta[\overline{\zeta_i}m_{S_i}(Y)]\big| =\alpha_m/2 . \]

\emph{Equality of node masses at \(h\) successive depths.} For \(1\le\ell\le h\) let \(P_{i,\ell}\) be the node with prefix
\[ (+,s_1^h,\ldots,s_{i-1}^h,(-s_i)^\ell). \]
A leaf in the support of \(Y\) with first sign \(+\) has the form \(u(t)\). Membership in \(P_{i,\ell}\) requires that its first \(i-1\) blocks agree with those of \(u(s)\) and that the first sign in block \(i\) be \(-s_i\). Since all \(h\) signs in this block of \(u(t)\) equal \(t_i\), the condition is the same for every \(\ell\). Thus every one of \(P_{i,1},\ldots,P_{i,h}\) has the same mass \(m_{S_i}(Y)\). This is where the length of the blocks enters the lower bound.

Fix \(\zeta\) as well as \(s\), and consider an arbitrary decomposition \(Y=a+b\) into leaf measures. Its two summands may assign mass to leaves outside the support of \(Y\). We therefore use the identity of node masses for \(Y\) before estimating its two summands. Averaging over the \(h\) nodes for each \(i\) gives
\[ \sum_{i=1}^m |m_{S_i}(Y)| \le \frac1h\sum_{\ell=1}^h\sum_{i=1}^m |m_{P_{i,\ell}}(a)| +\frac1h\sum_{i=1}^m\sum_{\ell=1}^h |m_{P_{i,\ell}}(b)|. \]
For each fixed \(\ell\), the nodes in the first sum over \(i\) are disjoint. Indeed, if \(i<i'\), the two prefixes take opposite signs at the start of block \(i\). Their absolute masses consequently sum to at most \(\|a\|_1\), and this remains the bound after averaging over \(\ell\). For the second term, the \(mh\) nodes are all distinct. Their squared masses occur in the definition of \(\|b\|_{H_n}^2\), so the Cauchy--Schwarz inequality gives
\[ \frac1h\sum_{i,\ell}|m_{P_{i,\ell}}(b)| \le\frac{\sqrt{mh}}{h} \Big(\sum_{i,\ell}|m_{P_{i,\ell}}(b)|^2\Big)^{1/2} \le\sqrt{m/h}\,\|b\|_{H_n}. \]
The two bounds together show that \(\sum_i|m_{S_i}(Y)|\) is at most \(\max\{1,\sqrt{m/h}\}(\|a\|_1+\|b\|_{H_n})\) for every decomposition. Taking the infimum and then averaging in \(\zeta\) gives
\[ \E_\zeta\|Y(s,\zeta)\|_{E_n(1)} \ge \min\{1,\sqrt{h/m}\}\sum_{i=1}^m\E_\zeta|m_{S_i}(Y)| \ge \min\{1,\sqrt{h/m}\}\,m\alpha_m/2 . \]
Since \(m\alpha_m\asymp\sqrt m\), this is the desired lower bound for every \(s\). Averaging over \(s\) gives the same bound for the joint \(L^1\)-norm and hence for the joint \(L^2\)-norm.

Finally take \(h=m\), so \(n=m^2+1\). Since \(F(s,\eta)\) is a unit point mass, \(\|F(s,\eta)\|_{E_n(1)}=1\) for every \((s,\eta)\). The estimate just proved gives \(\|\Pj F\|_{L^2(E_n(1))}\asymp\sqrt m\asymp n^{1/4}\). As \(A(F)=\sqrt{m^2+2}\) and \(B(F)=1\), estimate \eqref{gain} would require
\[ m^{1/2}\lesssim_\gamma(m^2+2)^{(1-\gamma)/2} \lesssim_\gamma m^{1-\gamma} \]
for every odd \(m\). Letting \(m\) tend to infinity proves \(\gamma\le1/2\).
\end{proof}

\section*{AI disclosure statement}
OpenAI's ChatGPT was used in developing the tree construction, the stopping and duality arguments for the one-sided martingale estimates, and the characterisation by semigroup time increments. It was also used in checking intermediate estimates and in drafting and revising the exposition. The accompanying Lean~4 certificates concern earlier proofs of Theorems~\ref{main} and~\ref{thm:increments}. The square function argument in Section~\ref{sec:end} and the new proof in Section~\ref{sec:spectral}, including the strengthened assertions of Theorem~\ref{thm:increments}, have not been formalised. Responsibility for the mathematical claims and their presentation rests with the author.

\raggedbottom

\end{document}